\documentclass[11pt,a4paper,reqno]{amsart}
\usepackage[T1]{fontenc}
\usepackage{lmodern}
\usepackage{amssymb,mathtools}
\usepackage{microtype}
\usepackage[a4paper,textwidth=154mm,textheight=231mm,centering,headheight=14pt,headsep=16pt]{geometry}
\usepackage{xcolor}
\usepackage[bookmarksnumbered,colorlinks,unicode]{hyperref}
\definecolor{refblue}{rgb}{0.08,0.22,0.38}
\hypersetup{linkcolor=refblue,citecolor=refblue,urlcolor=refblue,
  pdftitle={Non-oscillation of Real Analytic Gradient Trajectories},
  pdfauthor={Yinan Ding},
  pdfkeywords={gradient trajectories, non-oscillation, real analytic functions, o-minimal structures},
  pdfsubject={Gradient trajectories on real analytic Riemannian manifolds}}
\newtheorem{theorem}{Theorem}[section]
\newtheorem{proposition}[theorem]{Proposition}
\newtheorem{lemma}[theorem]{Lemma}
\newtheorem{corollary}[theorem]{Corollary}
\numberwithin{equation}{section}
\newcommand{\R}{\mathbb R}
\newcommand{\Ran}{\mathbb R_{\mathrm{an,pow}}}
\newcommand{\Nf}{\mathcal N}
\newcommand{\bp}{\mathfrak p}
\newcommand{\bq}{\mathfrak q}
\newcommand{\bu}{\mathfrak u}
\newcommand{\Up}{\mathcal U}
\newcommand{\Lo}{\mathcal L}
\newcommand{\dd}{\mathrm d}
\newcommand{\dt}{\frac{\dd}{\dd t}}
\newcommand{\tr}{^{\mathsf T}}
\newcommand{\eps}{\varepsilon}
\newcommand{\ip}[2]{\langle#1,#2\rangle}
\newcommand{\norm}[1]{\lVert#1\rVert}
\DeclareMathOperator{\dist}{dist}
\DeclareMathOperator{\sgn}{sgn}
\DeclareMathOperator{\diag}{diag}
\DeclareMathOperator{\id}{Id}
\newcommand{\doi}[1]{\href{https://doi.org/#1}{\nolinkurl{doi:#1}}}
\allowdisplaybreaks[2]
\title[Non-oscillation of analytic gradient trajectories]
  {Non-oscillation of Real Analytic Gradient Trajectories}
\author{Yinan Ding}
\address{Zhili College, Tsinghua University, Haidian District, Beijing 100084, China}
\email{dingyn23@mails.tsinghua.edu.cn}
\date{}
\thanks{\emph{Use of artificial intelligence.}
OpenAI Codex generated the mathematical proof, the Lean formalization
and the full text of this article. It was also used to search the
literature and to review the arguments. The author takes full
responsibility for the contents of the paper, its references and
the accompanying formalization.}

\begin{document}

\begin{abstract}
Let $\gamma$ be a gradient trajectory of a real analytic function on a
finite-dimensional real analytic Riemannian manifold. Suppose that its
omega-limit set consists of a single point $p$. We prove that for every
real analytic function germ $H$ at $p$ the sign of $H\circ\gamma$ is
eventually constant. This proves Moussu's strong gradient conjecture.
More generally, the trajectory eventually lies in or avoids each set
germ definable in the real field with restricted analytic functions
and real powers. In particular, the set of times at which it meets
a given subanalytic subset of the manifold has finitely many connected
components. The main estimate bounds the spherical length of the
normal displacement from a moving point on a definable graph. To rule
out repeated large excursions, we construct levels of the potential
on the normal spheres which the trajectory can cross in only one
direction. We extend these levels to the balls bounded by the spheres
while preserving the direction of crossing.
\end{abstract}

\maketitle

\section{Introduction}\label{sec:intro}

Let $\gamma$ be a nonconstant trajectory of the gradient of a real
analytic function and suppose that $\gamma(t)\to p$. Thom's gradient
conjecture asserts that in local coordinates centered at $p$ the
unit secants $\gamma(t)/|\gamma(t)|$ have a limit. Kurdyka, Mostowski
and Parusi\'nski \cite{KMP} proved that these secants describe a
curve of finite length on the unit sphere. Suppose now that the limiting
direction is tangent to an analytic hypersurface through $p$. Can
the trajectory cross the hypersurface infinitely often? Finite
spherical length alone leaves this possibility open. The plane curve
$(s,s^3\sin(1/s))$, $s\downarrow0$, crosses the first coordinate axis
infinitely often, although its slope from the origin, $s^2\sin(1/s)$,
has bounded derivative.

Let $M$ be a real analytic manifold of finite dimension $n$, let $g$
be a real analytic Riemannian metric on $M$, and let $f\colon M\to\R$
be real analytic. We consider a continuous curve
$\gamma\colon[0,\infty)\to M$ satisfying
\begin{equation}\label{e:flow}
 \dot\gamma(t)=\nabla_g f(\gamma(t))\quad (t>0),\qquad
 \omega(\gamma)=\{p\}.
\end{equation}
Here $\omega(\gamma)$ is the set of limits in $M$ of sequences
$\gamma(t_j)$ with $t_j\to\infty$. In particular $\gamma(t)\to p$.
Indeed, otherwise there is a relatively compact coordinate ball
about $p$ which the trajectory enters and leaves at arbitrarily
large times. A sequence of crossings of its boundary would have a
limit point different from $p$.

\begin{theorem}\label{t:analytic}
Assume \eqref{e:flow}. For every real analytic function germ $H$ at $p$
there are $T_H\ge0$ and $\sigma_H\in\{-1,0,1\}$ such that
\[
                 \sgn H(\gamma(t))=\sigma_H\qquad(t\ge T_H).
\]
In particular, if $S$ is given near $p$ by $H=0$, there is an open
neighborhood $U$ of $p$ containing a tail of $\gamma$ such that
$S\cap U$ is closed in $U$ and, for every $T\ge0$ with
$\gamma([T,\infty))\subset U$,
\begin{equation}\label{e:finite}
 \gamma([T,\infty))\subset S
 \quad\text{or}\quad
 \#\{t\ge T:\gamma(t)\in S\}<\infty .
\end{equation}
\end{theorem}

Sanz \cite[pp.~1045--1046]{Sanz} states Moussu's strong gradient
conjecture in terms of non-oscillation at $p$ with respect to locally
closed analytic hypersurfaces through $p$. Formula \eqref{e:finite}
makes the local quantifiers precise. The neighborhood $U$ may depend on the
chosen representative $S$, but works for every such $T$. No hypothesis
on the Hessian of $f$ at $p$ is needed.

We prove a more general assertion. Write $\Ran$ for the expansion of the
ordered real field by the restricted analytic functions and all the real
power functions. Throughout, \emph{definable} means definable in this
structure with real parameters. A set germ at $p$ is definable if it has
a definable representative in some analytic chart at $p$. This is
independent of the chart, since an analytic change of coordinates is
definable on a sufficiently small closed box.

\begin{theorem}\label{t:def}
Under \eqref{e:flow}, for every definable set germ $S$ at $p$ there
exists $T_S\ge0$ such that
\begin{equation}\label{e:eventual}
  \gamma([T_S,\infty))\subset S
       \quad\text{or}\quad
  \gamma([T_S,\infty))\cap S=\varnothing .
\end{equation}
\end{theorem}

Since $\gamma(t)\to p$, we may use any representative of $S$ in
\eqref{e:eventual}, increasing $T_S$ if necessary.

The image germ of $\gamma$ need not itself be definable. For example,
for the Euclidean gradient of $-x^3/3-y^2/2$ the curve
\[
             x(t)=(1+t)^{-1},\qquad y(t)=e^{-t}
\]
satisfies \eqref{e:flow} with $p=0$. If its image germ were definable,
then so would be $x\mapsto\exp(1-1/x)$ for small $x>0$, and hence
$s\mapsto\exp(s-1)$ for large $s$. This contradicts polynomial
boundedness of $\Ran$ (Section~\ref{sec:geo}).

\subsection{Finiteness on the whole trajectory}
The neighborhood in \eqref{e:finite} cannot simply be omitted.
For $f=-(x^2+y^2)/2$ and $\gamma(t)=(2e^{-t},0)$, the locally closed
hypersurface $S=(-1,1)\times\{0\}$ contains a tail but misses the
initial point. For globally specified test sets one has the following
consequence, which gives the two finiteness assertions of
\cite[\S2]{KMP} for trajectories as in \eqref{e:flow}.

\begin{corollary}\label{c:finiteness}
Assume \eqref{e:flow}. If $S\subset M$ has a definable germ at every
point of $\gamma([0,\infty))\cup\{p\}$, then
\[
       E_S:=\{t\ge0:\gamma(t)\in S\}
             =\bigcup_{i=1}^m I_i ,
\]
where the $I_i$ are intervals, possibly singletons. This holds in
particular for subanalytic $S$. If $S$ is a closed analytic subset
of $M$, then
\[
             E_S=[0,\infty)\quad\text{or}\quad \#E_S<\infty .
\]
\end{corollary}

\begin{proof}[Deduction of Theorem~\ref{t:analytic} and Corollary~\ref{c:finiteness}
from Theorem~\ref{t:def}]
The signs follow by applying \eqref{e:eventual} to
$\{H=0\}$ and $\{H>0\}$. For the assertions at finite times we use
analyticity of the curve, including at $0$.

We recall the short power series argument. In coordinates about
$\gamma(t_0)$, $t_0\ge0$, let $X$ be the expression of the vector
field in the chart and put $x_0=\gamma(t_0)$ in these coordinates. Write
\[
 X(x_0+z)=\sum_{j\ge0}P_j[z,\ldots,z],\qquad
 M_R=\sum_{j\ge0}\norm{P_j}R^j<\infty
\]
for some $R>0$, with the operator norms of the multilinear maps $P_j$. The coefficients of the
formal solution $x_0+\sum_{i\ge1}q_i s^i$ at $t_0+s$ are determined by
\[
 (m+1)q_{m+1}=[s^m]\,X\!\left(x_0+\sum_{i=1}^m q_i s^i\right).
\]
Choose $a>0$ so that $aM_R\le R$. With $S_N=\sum_{i=1}^N |q_i|a^i$,
summing the coefficient bounds and dropping the restriction on the
total degree of each product gives
\[
 S_{N+1}\le a\sum_{j=0}^N\norm{P_j}S_N^j
          \le aM_R\le R\qquad\text{if }S_N\le R .
\]
Since $S_0=0$, the series converges near $s=0$ and defines an analytic
solution. Local uniqueness identifies it with the given curve. For
$t_0=0$ the integral equation holds up to the lower endpoint by
continuity, so the same argument gives an extension across $0$.

Choose $U$ on which $H$ is analytic and $S\cap U=H^{-1}(0)$.
If $\gamma([T,\infty))\subset U$, then either $H\circ\gamma$ vanishes
on a tail, hence on $[T,\infty)$ by the identity theorem, or there
is a $T'\ge T$ with
\[
       E_S\cap[T,\infty)=\{t\in[T,T']:H(\gamma(t))=0\}.
\]
In the second case an infinite zero set would have an accumulation
point and again force identical vanishing. This proves \eqref{e:finite}.

For the corollary, each $t\in[0,T_S]$ has a relative interval
neighborhood $J$ on which $\gamma$ lies in a chart where $S$ is
definable. Shrinking $J$ if necessary, the coordinate functions of
$\gamma$ on $J$ are definable, as one sees by rescaling a closed
interval of analyticity to $[-1,1]$. Choose a finite subcover $J_i$.
Then
\[
       E_S=(E_S\cap[T_S,\infty))\ \cup\
                       \bigcup_i (E_S\cap J_i)
\]
is a finite union of intervals by \eqref{e:eventual} and o-minimality.
In coordinates the intersection of a subanalytic set with a sufficiently
small closed box is globally subanalytic \cite[\S\S2--3]{DM}.
If $S$ is closed analytic, $E_S$ is locally the zero set of an analytic
function of time, with the same interpretation at $0$. If it contains
a nondegenerate interval, local analytic continuation and closedness
give $E_S=[0,\infty)$. Otherwise each of the finitely many components
is a point.
\end{proof}

\subsection{Previous results}
In the plane, non-oscillation follows from the direction in which a
trajectory crosses an analytic half-branch, once spiralling about the
origin has been excluded \cite[Proposition~2.1]{KMP}. Sanz
\cite[Theorem~1]{Sanz} proved the conjecture in dimension three when
the Hessian is nonzero at every critical point. In the same dimension,
Fortuny and Sanz \cite{FS} proved non-oscillation for a trajectory
infinitely near an analytic curve on which the gradient does not
vanish identically. Grandjean and Sanz
\cite[Theorem~1]{GS} treated a real analytic surface with an isolated
singularity at which the ambient analytic function is critical. For
the metric induced by an ambient analytic metric they proved
non-oscillation of restricted gradient trajectories accumulating
at the singularity.

Kurdyka, Mostowski and Parusi\'nski \cite[\S2]{KMP} attribute the
finiteness question independently to Moussu and Kurdyka. Conjecture
(F) of Kurdyka \cite[p.~781]{Kurdyka} also considers $C^1$ potentials
definable in an arbitrary o-minimal structure. Our hypotheses on both
the potential and the metric are analytic. For definable $C^1$
potentials, Do, Jentzen and Kuckuck \cite[Theorem~1.1]{DJK} prove
finite spherical length even for unbounded Euclidean gradient
trajectories. In their proof they change the energy variable on
each sphere about a fixed point. We shall use a related construction
in Section~\ref{sec:length}. Here the center of the sphere moves on
a graph, and we must estimate the contribution of its tangential
velocity to the derivative of the new energy.

\subsection{Outline of the proof}
In a chart at $p$ replace $f$ by $-f$, keeping the letter $f$ for
the new function, and denote the trajectory by $x$. The equation is
\begin{equation}\label{e:local}
       x(t)\longrightarrow0,\qquad
       g(x(t))(\dot x(t),v)=-Df(x(t))[v]\quad(v\in\R^n).
\end{equation}
We may assume $n>0$, since in dimension zero the curve is constant.
We work on a coordinate box where $f,g$ are definable and $g$, $g^{-1}$
and $Dg$ are bounded. Only a tail of the curve will be used.

Suppose \eqref{e:eventual} fails. We shall find a definable graph $P$
of dimension $k<n$ and normal coordinates
\[
             x=P(b)+\Nf(b)u,\qquad \rho=|u|,
\]
in which $b(t)$ already satisfies \eqref{e:eventual} for every
definable subset of the base. The choice of $P$ has two further
consequences. The quotient $u/h(b)$ cannot tend to a nonzero vector
for any positive definable $h$. Also, if $u/|u|$ converges, then
$(b,\rho)$ cannot satisfy \eqref{e:eventual} for all definable sets.
This reduction, proved in Section~\ref{sec:normal}, uses no gradient
inequality.

Suppose first that $0<\limsup\rho/h(b)<\infty$. On a tail the
displacement lies in a ball of radius $Ch(b)$. A change of coordinates
in the ball cancels the mixed terms of lowest order in the metric
(Section~\ref{sec:metric}). We show that the rescaled curve in the ball
has finite length. Its limit gives a nonzero limit of $u/h(b)$, a
contradiction.

In the remaining case, for each $h$ either $\rho/h(b)\to0$ or
$\limsup\rho/h(b)=\infty$. In the latter alternative we have to prove
that $\rho/h(b)\to\infty$. Consider a single excursion during which
$\rho$ rises far above $h(b)$ and falls back to $h(b)$. On the normal
spheres the values of the potential fall into finitely many groups
separated by levels which the trajectory can cross only downwards.
The estimate in Section~\ref{sec:length} expresses each increment of
$\log(\rho/h(b))$ within one group as the integral of a function of
fixed sign, up to a bounded error. Thus a sufficiently large rise
and fall forces a change of group.

Between excursions $\rho$ may vanish, and the levels defined on the
spheres then cease to be available. In Sections~\ref{sec:radius}
and~\ref{sec:inside} we choose a comparison radius above any prescribed
lower radius and extend the requisite levels into the balls, preserving
the direction of crossing. Finitely many levels can account for only
finitely many large excursions. We can then settle all comparisons
of $\rho$ with definable radii and apply the spherical length
estimate on a whole tail, obtaining the second contradiction.

\section{Definable functions and sets}\label{sec:geo}

We recall the two facts about $\Ran$ used below. A restricted analytic
function is the restriction to $[-1,1]^m$ of a function analytic in a
neighborhood of the box, extended by zero outside the box. The power
function of exponent $\alpha\in\R$ has value $s^\alpha$ for $s>0$ and
zero for $s\le0$. Each exponent is fixed. In particular, for every
sufficiently small $\delta>0$, the germ of a function $f$ analytic at the
origin is definable, since
\[
     f(x)=\widetilde{f_\delta}(x/\delta),\qquad
     f_\delta(z)=f(\delta z),\qquad |x|_\infty\le\delta ,
\]
where the tilde denotes restriction and extension by zero.

By Miller's theorem \cite{Miller}, $\Ran$ is o-minimal and polynomially
bounded. Thus a definable subset of the line is a finite union of
points and intervals, and for every definable $G\colon\R\to\R$ there
is an integer $m$ such that $|G(t)|\le t^m$ for all sufficiently large
$t$. See also \cite[\S2.5]{DM}.

We use the preparation theorem of van den Dries and Speissegger
\cite[Theorem~2.1]{DS} for a single function. Let $G(q,s)$ be definable,
where $s$ is real. There is a finite definable cover of its domain
such that on each member
\begin{equation}\label{e:prep}
 G(q,s)=A(q)|s-\theta(q)|^\alpha u(q,s),\qquad
 s\ne\theta(q),\qquad |u(q,s)-1|<\tfrac12.
\end{equation}
Here $A,\theta,u$ are definable, $\alpha$ is constant on the member,
and $A$ is allowed to vanish. To reduce to a function defined everywhere,
extend by zero. One may add a dummy parameter if necessary.

\subsection{Geometric preliminaries}
We use the usual consequences of o-minimality
\cite[\S4]{DM}. We specify the versions that we need. For a finite
family of definable sets of pairs $(q,s)$, $s\in\R$, one may partition
the base into finitely many definable pieces and, over each, choose
finitely many ordered continuous definable functions of $q$. On each
graph and in each intervening open interval, including the two unbounded
intervals, membership in each set is constant. In particular a definable
family of finite sets of real numbers has uniformly bounded cardinality.
We use definable choice for nonempty fibers. Derivatives, one-sided
limits, suprema and infima, whenever finite, are definable in families.

For each finite $j$, definable maps are piecewise $C^j$. On an open
domain they are $C^j$ outside a closed definable subset of smaller
dimension, where closedness can be taken relative to the domain.
We use $\dim\varnothing=-\infty$. The dimension of a finite union is
the largest dimension of its members, a definable image has dimension
at most that of its domain, and
\[
  \dim(\overline E\setminus E)<\dim E\qquad(E\ne\varnothing).
\]
In particular the boundary of a definable set has empty interior.
Every definable set is a finite Boolean combination of open definable
sets, as follows by induction from
$E=\overline E\setminus(\overline E\setminus E)$.

Use Euclidean norms on coordinate spaces and the induced operator
norms on linear and multilinear maps, unless a metric is indicated.
We shall need graphs with a uniform bound on their differential
throughout the open base. By a graph we mean a map
$P\colon D\to\R^n$, $D\subset\R^k$ open, together with a linear map
$\pi\colon\R^n\to\R^k$ such that $\pi P(b)=b$.

\begin{lemma}\label{l:graphs}
Let $E\subset\R^n$ be nonempty and definable of dimension $k$. Finitely many
definable $C^3$ graphs $P_i\colon D_i\to E$ with
$\norm{\pi_i}\le1$ and $\norm{DP_i}\le2$ cover $E$ up to a definable
set of dimension less than $k$.
\end{lemma}

\begin{proof}
Discard cells of dimension less than $k$ in a $C^3$ decomposition.
Take a finite $1/2$-net in the closed unit ball of linear maps
$\R^n\to\R^k$. For each tangent $k$-plane $T$, approximate a map
which is isometric on $T$ by a member $\pi$ of the net. Then
\[
          |\pi v|\ge |v|/2\qquad(v\in T).
\]
For each $\pi$ restrict to the part of the cell on which this inequality
holds. The fibers of $\pi$ there are discrete, by the inverse function
theorem, and hence finite. Definable choice and the uniform bound on
their size give finitely many definable inverse branches. Decompose their
domains into $C^3$ cells on which the branches are $C^3$. The images of
the cells of dimension less than $k$ may be discarded. On a remaining
branch $\pi DP_i=\id$ and $\operatorname{im}DP_i\subset T$, so
$|DP_i v|\le2|\pi DP_i v|=2|v|$.
\end{proof}

\subsection{A relative derivative bound}
For a nonempty closed set $Z$ write $d_Z(q)=\dist(q,Z)$. The
letters $c,C$ denote positive constants which may vary from line to
line. We write $u\lesssim v$ if $u\le Cv$ for nonnegative
$u,v$, and $u\asymp v$ if both inequalities hold.

\begin{lemma}\label{l:log}
For a definable $G\colon\R^m\to\R$, $m\ge1$, there is a nonempty closed
definable $Z$ of dimension less than $m$ such that $G$ is $C^1$ off
$Z$ and
\begin{equation}\label{e:log}
                d_Z(q)\norm{DG(q)}\le C|G(q)|\qquad(q\notin Z).
\end{equation}
\end{lemma}

\begin{proof}
Include in $Z$ the origin, the exceptional set for $C^1$ regularity,
and the boundary of $\{G=0\}$. In the interior of that zero set the
assertion is immediate. For a coordinate vector $v$ put
$R_v=|DG[v]/G|$ on the open set where $G$ is $C^1$ and nonzero.
Add to $Z$ the closures of the exceptional set for $C^1$ regularity
of $R_v$ and of the boundaries of the three sign sets of $DR_v[v]$.
Make these choices for all coordinate directions. The resulting $Z$
still has dimension less than $m$.

If $G(q)\ne0$ and $R_v(q)>0$, choose one of the two directions
$\pm v$ so that $R_v$ is nondecreasing along the segment of length
$d_Z(q)/2$ starting at $q$. Suppose $d_ZR_v$ were unbounded.
For each $T>0$ we could choose such a segment, with endpoints
$q_0(T),q_1(T)$, so that $R_v(q_0)|q_1-q_0|>T$. Both endpoints may
be chosen definably in $T$. The directional derivative of $\log|G|$
has constant sign on this segment and absolute value at least
$R_v(q_0)$. Hence
\[
 \max\left\{\left|\frac{G(q_1)}{G(q_0)}\right|,
             \left|\frac{G(q_0)}{G(q_1)}\right|\right\}>e^T .
\]
The left side is definable in $T$, contradicting polynomial boundedness.
Combining the bounds for the coordinate directions proves
\eqref{e:log}.
\end{proof}

Whenever a function is given on an open subset, we may extend it by
zero and include the boundary of the domain in $Z$. Logarithms in the
proof, here and below, occur in ordinary calculus. The expressions
$D\log|G|=DG/G$ are definable wherever they are used.

\section{Normal coordinates along an oscillating curve}\label{sec:normal}

Let $x\colon[t_0,\infty)\to\R^n$ be a $C^1$ curve tending to the origin.
In this section we assume that it oscillates, in the sense that some
definable set and its complement both meet every tail of $x$. We shall
choose a graph so that the normal displacement is small compared
with the distance of the base point to any fixed lower-dimensional
exceptional set. Normality here refers to the inner product at the
point of the graph. We use affine normal spaces in the chart.

We use ultrafilters on the Boolean algebra of definable subsets of a
Euclidean space. Thus a family $\bq$ contains the whole space, is
closed under finite intersections and passage to supersets, and
contains exactly one of $E,E^c$ for every definable $E$. Write
$b(t)\to\bq$ if for each $E\in\bq$ there is a $T_E$ such that
$b(t)\in E$ for $t\ge T_E$. Call $\bq$ full-dimensional if it contains
no set of dimension less than that of the space. In that case
$E\in\bq$ implies $\operatorname{int}E\in\bq$, since $\dim\partial E$
is smaller. Two definable functions give the same germ at $\bq$ if
they agree on a member of $\bq$. We use such germs on open members of
$\bq$, shrinking these sets finitely many times when needed.

\begin{proposition}\label{p:normal}
If $x$ oscillates, there exist an integer $0\le k<n$, a definable
$C^3$ graph $P\colon D\to\R^n$ of bounded slope, and a definable
$C^2$ orthonormal normal frame $\Nf$ along $P$ for the metric $g$,
such that on a tail
\begin{equation}\label{e:normal}
 x(t)=P(b(t))+\Nf(b(t))u(t),\qquad
 b(t)\in D\subset\R^k,\quad u(t)\in\R^{n-k}.
\end{equation}
Here $b,u$ are $C^1$. For a full-dimensional ultrafilter $\bq$ on
the base and $\rho=|u|$ we have
\begin{equation}\label{e:thin}
 b(t)\to\bq,\qquad b(t)\to0,\qquad \rho(t)\to0,\qquad
 \rho(t)=o\big(d_Z(b(t))\big)
\end{equation}
for every nonempty closed definable $Z\subset\R^k$ of dimension
less than $k$. The set $\{t:\rho(t)>0\}$ is unbounded.

If $\rho$ is eventually positive, each of the following is impossible.
\begin{enumerate}
\item[\rm(i)] $u(t)/h(b(t))\to v\ne0$ for some positive definable germ
$h$ at $\bq$.
\item[\rm(ii)] $u(t)/\rho(t)$ converges and membership of
$(b(t),\rho(t))$ in each definable subset of $\R^{k+1}$ is eventually
constant.
\end{enumerate}
\end{proposition}

\begin{proof}
Since definable sets are finite Boolean combinations of open definable
sets, we may choose an open definable $O_0$ which $x$ enters and leaves
at arbitrarily large times. Choose an ultrafilter $\bu$ on
\emph{all} subsets of the time axis containing the tails and the set
$\{t:x(t)\in O_0\}$. A property holds along $\bu$ if it holds on a
member of $\bu$. In particular, all the choices of points made along
$\bu$ below are unrestricted by definability.

Let $\mathcal O$ consist of the open definable sets $O$ for which
$x(t)\in O$ along $\bu$ but $x$ is not eventually in $O$. For each
such $O$ put $r_O(t)=\dist(x(t),O^c)$. Then $0\in\partial O$,
$r_O>0$ along $\bu$ and $r_O(t)\to0$. For a nonnegative function $d$
of time write
\[
 d\in\mathcal I
 \quad\Longleftrightarrow\quad
 d\le C r_O\ \text{along }\bu\text{ for some }C>0
             \text{ and some }O\in\mathcal O .
\]
This family is closed under addition, since of two radii one is at
least as large as the other along $\bu$. It is also closed under
multiplication by positive constants and passage to smaller functions.
Consequently, along $\bu$,
\begin{equation}\label{e:ideal}
        d\in\mathcal I,\quad d'\notin\mathcal I
        \quad\Longrightarrow\quad d=o(d').
\end{equation}

We first explain how to pass from a set of times in $\bu$ to a
whole tail. Suppose $W$ is open and definable and
\begin{equation}\label{e:transferOpen}
       y(t)\in W\ \text{along }\bu
          \quad\text{whenever}\quad |y-x|\in\mathcal I .
\end{equation}
Then $x$ is eventually in $W$. In fact, taking $y=x$ shows that
otherwise $W\in\mathcal O$. Taking $y(t)$ to be a nearest point
of $W^c$ to $x(t)$ would now contradict \eqref{e:transferOpen}, since
$|y-x|=r_W$.

\medskip
\noindent\emph{Choice of the graph.}
Among all definable sets $E$ for which there are points $a(t)\in E$
along $\bu$ with $|a-x|\in\mathcal I$, choose one of least dimension
$k$. Each $\partial O$, $O\in\mathcal O$, is such a set, so $k<n$.
Apply Lemma~\ref{l:graphs}. Minimality excludes the remainder, and
one of the finitely many graphs contains $a(t)$ along $\bu$. Write
\[
     a=P(b_0),\qquad b_0\in D,\qquad \pi P(b_0)=b_0 .
\]
For every $Z$ as in the proposition,
\begin{equation}\label{e:distance}
                       d_Z(b_0)\notin\mathcal I .
\end{equation}
Indeed, join $b_0$ by a shortest segment to $Z$. If the segment lies
in $D$, its lift to the graph has length at most $C d_Z(b_0)$.
If it first meets $\partial D$, the lift up to that point has the same
length bound and has a limit. Its limit projects to $\partial D$ and
hence belongs to $\overline{P(D)}\setminus P(D)$. In both cases the
distance from $a$ to a point of
\[
          P(Z\cap D)\ \cup\ \big(\overline{P(D)}\setminus P(D)\big)
\]
is at most $C d_Z(b_0)$. Membership of $d_Z(b_0)$ in $\mathcal I$
would contradict minimality, since both sets have dimension less
than $k$.

Let $|y-x|\in\mathcal I$. Then $|\pi y-b_0|\in\mathcal I$ and, by
\eqref{e:ideal} and \eqref{e:distance},
$|\pi y-b_0|=o(d_Z(b_0))$ along $\bu$. In particular, the segment from
$b_0$ to $\pi y$ lies in $D$, by taking $Z=\partial D$ when the latter
is nonempty. Hence
\[
       |y-P(\pi y)|\le |y-a|+C|\pi y-b_0|\in\mathcal I .
\]
For each definable $A\subset\R^k$, the point $b_0$ lies along $\bu$
in the interior of either $A$ or its complement, by
\eqref{e:distance} for $\partial A$. Every such $\pi y$ lies in that
same open set along $\bu$. Applying \eqref{e:transferOpen} to its
inverse image by $\pi$ proves that $\bar b=\pi x$ eventually lies
there. The sets containing $\bar b$ eventually therefore form an
ultrafilter $\bq$. It is full-dimensional by \eqref{e:distance}
applied to the closure of any lower-dimensional set.

For each fixed $\eps>0$, apply \eqref{e:transferOpen} also to the
two open conditions on $y$ given by $\pi y\in D$ and, respectively,
\[
      |y-P(\pi y)|<\eps,\qquad
      |y-P(\pi y)|<\eps\,d_Z(\pi y).
\]
The second follows along $\bu$ from \eqref{e:ideal} and
$d_Z(\pi y)/d_Z(b_0)\to1$. It follows on the whole tail that
\begin{equation}\label{e:beforeNormal}
  D_0(t):=|x(t)-P(\bar b(t))|\longrightarrow0,\qquad
                  D_0=o(d_Z(\bar b)).
\end{equation}
We also have $D_0\in\mathcal I$.

\medskip
\noindent\emph{Passage to the normal frame.}
If $k=0$, then $P$ is the origin and a fixed orthonormal frame
suffices. All conditions involving $Z$ are then vacuous. Suppose
$k>0$. Since $P(\bar b)\to0$, we may restrict $D$ to an open member
of $\bq$ where $P$ takes values in the coordinate box. By definable
choice and piecewise smoothness we may, after a further restriction,
take a $C^2$ matrix $\Nf$ satisfying
\[
    DP\tr g(P)\Nf=0,\qquad \Nf\tr g(P)\Nf=\id .
\]
The matrices $A_0=(DP(\bar b),\Nf(\bar b))$ and $A_0^{-1}$ are
uniformly bounded. Indeed $\pi DP=\id$ and
\[
 |DP\,v+\Nf w|_{g(P)}^2=|DP\,v|_{g(P)}^2+|w|^2
        \asymp |v|^2+|w|^2 .
\]
Apply Lemma~\ref{l:log} to the entries of $DP$ and $\Nf$, adding
$\partial D$ to the exceptional set $Z_0$. For fixed $K$, on
$|b-\bar b|\le K D_0$ we have
\[
 \norm{D^2P(b)}+\norm{D\Nf(b)}\le C/d_{Z_0}(\bar b),
       \qquad D_0/d_{Z_0}(\bar b)\longrightarrow0.
\]
Thus $\Phi(b,u)=P(b)+\Nf(b)u$ has derivative $A_0+o(1)$ on the ball
of radius $K D_0$ about $(\bar b,0)$. Take
$K>4\sup\norm{A_0^{-1}}$. When $D_0>0$ the map
\[
                  w\longmapsto w+A_0^{-1}(x-\Phi(w))
\]
has Lipschitz constant at most $1/4$ for all large times and moves
the center by at most $K D_0/4$. Its unique fixed point in the closed
ball lies in the interior. When $D_0=0$ take $(b,u)=(\bar b,0)$.
The resulting choice agrees locally with the inverse of $\Phi$.
For $D_0>0$ this follows from uniqueness in the moving ball. At a zero
of $D_0$ it follows by continuity there, since
\[
                   |b-\bar b|+|u|\le 2K D_0 .
\]
This proves the required $C^1$ regularity. The same inequality
gives $\rho\in\mathcal I$ and \eqref{e:thin}. In particular $b$ and
$\bar b$ are eventually on the same side of each fixed definable
boundary, by \eqref{e:beforeNormal}. For $k=0$ equivalence of norms gives $\rho\asymp D_0$, so again
$\rho\in\mathcal I$.

\medskip
\noindent\emph{Exclusion of the two limits.}
If $u$ vanished eventually, $x=P(b)$ would have eventually constant
membership in every definable set. Hence $\rho>0$ at arbitrarily
large times. Suppose now that $\rho$ is eventually positive and that
(i) or (ii) holds. Put $s=h(b)$ in (i) and $s=\rho$ in (ii), with
$v$ the corresponding limit. Then $s\asymp\rho$ and
\[
        X=P(b)+s\Nf(b)v,\qquad |x-X|=o(s).
\]
Since $\rho\in\mathcal I$, there is an $O\in\mathcal O$ such that
$\rho\le C r_O$ along $\bu$. In particular, for some $c>0$,
\[
             \dist(X,O^c)\ge r_O-|x-X|\ge cs
                    \qquad\text{along }\bu.
\]
The inequality $\dist(X,O^c)\ge cs$ is a definable condition on $b$ in
(i) and on $(b,\rho)$ in (ii). Its truth value is eventually constant
and therefore agrees with its value along $\bu$. It follows that
$x$ is eventually in $O$, contrary to the choice of $O$.
\end{proof}

\section{Comparison of radii and differentiation in the base}\label{sec:scale}

Fix the coordinates given by Proposition~\ref{p:normal}. Each real
definable germ $G$ at $\bq$ has a limit in the extended line. It is
\[
      \sup\{s\in\R:\{b:G(b)>s\}\in\bq\},
\]
with the usual conventions at the endpoints. The same applies to
ratios with nonvanishing denominator. An inequality along $\bq$ means
that its locus belongs to $\bq$. We use $O$ and $o$ in this sense,
with the member of $\bq$ allowed to depend on the error tolerance.
These conventions apply to other ultrafilters on definable sets as well.

\subsection{The alternatives for the radius}
Suppose first that some positive definable germ $h$ satisfies
\begin{equation}\label{e:comparable}
 0<\limsup_{t\to\infty}\frac{\rho(t)}{h(b(t))}<\infty .
\end{equation}
Then, along $\bq$,
\begin{equation}\label{e:smallh}
          h\longrightarrow0,\qquad h=o(d_Z)
                     \quad\text{for every $Z$ as in \eqref{e:thin}}.
\end{equation}
Indeed, take $t_i\to\infty$ with $h(b(t_i))\le C\rho(t_i)$.
By \eqref{e:thin}, both $h$ and $h/d_Z$ tend to zero on this
sequence. The limits along $\bq$ must have these same values.

If \eqref{e:comparable} never holds, the positive definable germs
at $\bq$ fall into two classes
\begin{equation}\label{e:classes}
 \Up=\left\{h:\frac{\rho(t)}{h(b(t))}\to0\right\},\qquad
 \Lo=\left\{l:\limsup_{t\to\infty}\frac{\rho(t)}{l(b(t))}=+\infty\right\}.
\end{equation}
Both are closed under multiplication by positive constants. For
$l\in\Lo$ and $h\in\Up$ we have $l=o(h)$ along $\bq$. Otherwise the
limit of $l/h$ gives $l\ge ch$ eventually, contrary to
$\limsup\rho/l=+\infty$. In particular every $l\in\Lo$ satisfies
\eqref{e:smallh}, since $1,d_Z\in\Up$.

Introduce an independent variable $r$. Let $\bp$ be the family of
definable sets in $\R^k\times\R$ containing a set of the form
\begin{equation}\label{e:cut}
 \{(b,r):b\in D',\ l(b)<r<h(b)\},\quad
       D'\in\bq,\quad l\in\Lo\cup\{0\},\quad h\in\Up .
\end{equation}
The functions in \eqref{e:cut} are understood to be defined on $D'$.
Any finite number of these intervals have nonempty intersection over
a possibly smaller member of $\bq$, because the largest lower endpoint
is of smaller order than the smallest upper endpoint. A maximum or
minimum of a finite list of germs equals one of them along $\bq$.

In fact $\bp$ is a full-dimensional ultrafilter. Given a definable
set $E$, subdivide in $r$ as in Section~\ref{sec:geo}, adjoining the
two graphs $0,1$. Over the base piece selected by $\bq$, classify the
positive dividing functions by \eqref{e:classes}. The open interval
between the largest lower endpoint and the smallest upper endpoint
lies entirely in $E$ or entirely in its complement. Shrinking the base
to an open member of $\bq$ and taking continuous representatives shows
that every member of $\bp$ contains an open member. We have, along $\bp$,
\begin{equation}\label{e:comparisons}
       b\to\bq,\qquad l(b)=o(r)\ (l\in\Lo),\qquad
       r=o(h(b))\ (h\in\Up).
\end{equation}
Here the strict comparisons give little $o$ because we may multiply
each germ by an arbitrary positive constant. Our task in
Sections~\ref{sec:radius}--\ref{sec:return} will be to prove that the
\emph{actual} pair $(b(t),\rho(t))$ tends to $\bp$. This does not
follow from the definition of $\Lo$.

\subsection{Two scales}
We shall use the following two choices of a parameter $q$ and a
positive scale $a=a(q)$,
\begin{equation}\label{e:two}
 \begin{aligned}
    q=b,&\qquad a=h(b) &&\text{along }\bq,\quad
                h\text{ a positive definable germ satisfying \eqref{e:smallh}},\\
    q=(b,r),&\qquad a=r &&\text{along }\bp .
 \end{aligned}
\end{equation}
The first choice will also be used with $h\in\Lo$. In either case
$a\to0$. Every assertion below is local on an open member of the
indicated ultrafilter.

\begin{lemma}\label{l:scale}
Let $(q,a)=(b,h(b))$ or $((b,r),r)$ as in \eqref{e:two}. For a
definable scalar germ $G(q)$,
\begin{equation}\label{e:scale}
        a\norm{DG}\le C_G |G|,\qquad
        G=O(1)\ \Longrightarrow\ a\norm{DG}=o(1).
\end{equation}
\end{lemma}

\begin{proof}
In the first case the first estimate follows from \eqref{e:log}
and \eqref{e:smallh}. If $k=0$ the differential in $b$ is zero.
In the second case we claim that for any fixed $E\in\bp$,
\begin{equation}\label{e:ballcut}
               B((b,r),r/2)\subset E\qquad\text{along }\bp .
\end{equation}
Choose an interval as in \eqref{e:cut} inside $E$ with open base
$D'$. Since $r=o(d_Z(b))$, displacements of $b$ of size at most
$r/2$ stay in $D'$ by taking $Z=\partial D'$ if nonempty. If $g$ is a
positive endpoint, enlarge $Z$ by the exceptional set of
Lemma~\ref{l:log} for $g$ and the boundary of its positivity set.
For $k>0$,
\[
 \sup_{|\tilde b-b|\le r/2}
       r\norm{D\log g(\tilde b)}
   \le \frac{Cr}{d_Z(b)-r/2}=o(1),\qquad
 \frac{g(\tilde b)}{g(b)}=1+o(1)
\]
uniformly on that ball. For $k=0$ the ratio is one. By
\eqref{e:comparisons}, even after these displacements the open
interval contains $[r/2,3r/2]$. This proves \eqref{e:ballcut}.
Now take $E$ to be the complement of the exceptional set in
\eqref{e:log} for $G$. Its distance estimate gives
$r\norm{DG}\le 2C|G|$.

In either case, if $G$ is bounded, apply the first estimate to
$G-G_0$, where $G_0$ is its limit.
\end{proof}

\subsection{Derivatives with parameters}
The estimates in \eqref{e:scale} apply to a fixed germ. We need
estimates uniform in a further variable $y$. In particular, for a
moving base point the derivative in the direction $\dot q$ has to be
estimated in terms of the variation of finitely many bounded functions
of $q$.

Let $Y_q$ be a definable family of uniformly bounded sets, and let
$G(q,y)$ be a definable function with differentials $D_qG,D_yG$.
For a sphere we take the tangential differential in $y$, and for a
closed ball the differential of a function defined in a neighborhood.
On restricting to a definable subset we keep the given differentials.
All we require of them is definability and the chain rule along
differentiable sections. Write $H=\norm{D_yG}$.

\begin{lemma}\label{l:parameter}
Fix $C_0>0$. Uniformly for $y\in Y_q$,
\begin{align}
      a\norm{D_qG}&\lesssim |G|+H,\label{e:par}\\
      a\norm{D_qG}&\le o(1)(1+H) \qquad (|G|\le C_0).\label{e:bounded}
\end{align}
Moreover, there exist finitely many bounded definable $C^1$ germs
$g_\nu(q)$ on a common open member of the ultrafilter such that,
writing $R_g(v)=\sum_\nu|Dg_\nu[v]|$, we have for all $y$ and $v$
\begin{align}
 |D_qG[v]|&\lesssim(1+H)R_g(v) && (|G|\le C_0),\label{e:dir}\\
 |D_qG[v]|&\lesssim H R_g(v) && (G=0).\label{e:zero}
\end{align}
\end{lemma}

\begin{proof}
For any definable section $s(q)\in Y_q$ let $G_s(q)=G(q,s(q))$.
Full dimension allows restriction to an open set on which $s,G_s$
are $C^1$. The chain rule and \eqref{e:scale} give
\[
 a\norm{D_qG(q,s(q))}
 \le a\norm{DG_s}+a H(q,s(q))\norm{Ds}
 \le C_s|G_s|+o(1)H(q,s(q)).
\]
If \eqref{e:par} failed, the infimum of $(|G|+H)/(a\norm{D_qG})$
over the fibers where $D_qG\ne0$ would have limit zero. Choose
$s$ definably with quotient within $a$ of this infimum. The last
display contradicts convergence of the quotient to zero.
On $|G_s|\le C_0$ one also has $a\norm{DG_s}=o(1)$. If
\eqref{e:bounded} failed for some positive error tolerance, a section
violating that bound would give a contradiction in the same way.

For \eqref{e:dir} restrict to $|G|\le C_0$ and put $W=1+H$. For
\eqref{e:zero} restrict to $G=0$ and put $W=H$. Where $W=0$,
\eqref{e:par} already gives $D_qG=0$. On the remaining fiber consider
the linear forms $\eta_y=D_qG(q,y)/W(q,y)$. They are bounded in norm
by $C/a$ for fixed $q$. We claim there are finitely many definable
sections $s_i$ such that
\begin{equation}\label{e:span}
                    |\eta_y(v)|\le C\sum_i|\eta_{s_i}(v)|
                     \qquad\text{for all }y,v .
\end{equation}
There is nothing to prove for an empty fiber. Fix a basis
$v_1,\ldots,v_d$. If $\sup_y|\eta_y(v_1)|>0$, choose $s_1$ definably
so that $|\eta_{s_1}(v_1)|$ is at least half the supremum. Replace
each form by
\[
     \eta_y^{(1)}
          =\eta_y-\frac{\eta_y(v_1)}{\eta_{s_1}(v_1)}\eta_{s_1}.
\]
The coefficient has absolute value at most two. If the supremum
vanishes, leave the forms unchanged. Repeat on the residual family
in the next direction. Each step preserves vanishing on the preceding
basis vectors. After $d$ steps the remainder vanishes, and substitution
gives \eqref{e:span} with a constant depending only on $d$.
The finitely many decisions about zero suprema are fixed on a common
open member, on which the sections may also be taken $C^1$.

Finally,
\[
 |\eta_{s_i}(v)|
 \le \frac{|DG_{s_i}[v]|}{W(q,s_i(q))}+|Ds_i[v]|.
\]
In the first case $G_{s_i}$ is bounded and $W\ge1$. In the second
case $G_{s_i}$ vanishes identically. The components of the sections
in both cases and the functions $G_{s_i}$ in the first case give
the required list.
\end{proof}

\section{The metric in normal coordinates}\label{sec:metric}

Put $g_0=g(P)$ and $G=(DP)\tr g_0 DP$. For a scalar function $\varphi$
we regard $D\varphi$ as a column in matrix expressions, so that
$D\varphi[v]=(D\varphi)\tr v$. A subscript $0$ on a scalar product refers to $g_0$.
All estimates in this section are uniform on the indicated compact
fiber. When $k=0$, matrices and maps on the base of the graph are
interpreted on the zero vector space.

\subsection{Spheres and balls}
Where $\rho>0$ the spherical coordinates are
\begin{equation}\label{e:sphere}
  q=(b,r),\quad r=\rho,\quad y=u/\rho\in S^{n-k-1},\qquad
  T(q,y)=P(b)+r\Nf(b)y.
\end{equation}
In estimating the metric we regard $r$ as a base coordinate
independent of $b$, and work along $\bp$.

For the ball take $q=z$, $r=h(z)$ with $h$ a \emph{positive definable}
germ satisfying \eqref{e:smallh}, represented by a $C^2$ function
on an open member of $\bq$. Fix $M>1$ and take $|y|\le M$. The
simplest rescaling would give $P(z)+r\Nf(z)y$. Its differential
in $z$ contains the term $Dr[v]\Nf y$, which contributes
\[
          \ip{Dr[v]\Nf y}{r\Nf w}_0=r\,Dr[v]\ip{y}{w}
\]
to the mixed block at $g_0=g(P(z))$. On a sphere $\ip{y}{w}=0$.
In the ball the mixed term would introduce $Dr[v]/r$ into the
equation for $\dot y$.

We modify the rescaling by a vector tangent to the graph. Set
$A=DP$, $\nu=Dr$ and
\begin{equation}\label{e:ball}
 \begin{aligned}
 X&=AG^{-1}\nu,\qquad \kappa=\nu\tr G^{-1}\nu=|X|_0^2,\\
 \tau&=\frac{|y|^2-1}{1+\sqrt{1-\kappa(|y|^2-1)}},\\
 W&=\Nf(z)y-\tau X,\qquad T(z,y)=P(z)+rW .
 \end{aligned}
\end{equation}
Indeed, Lemma~\ref{l:log} and \eqref{e:smallh} give
$|\nu|\le Ch/d_Z=o(1)$ for a suitable $Z$ if $k>0$.
Hence $\kappa=o(1)$ and the radicand exceeds $1/2$. The formula for
$\tau$ is the bounded root of
$\kappa\tau^2-2\tau+|y|^2-1=0$, including at $\kappa=0$.
It gives $\tau=0$ on $|y|=1$, so the parametrizations agree there.
Since $A\tr g_0 X=\nu$ and $\Nf\tr g_0 X=0$, we have
\begin{equation}\label{e:ortho}
    A\tr g_0W=-\tau\nu,\qquad |W|_0^2=|y|^2+\kappa\tau^2=1+2\tau .
\end{equation}
These two identities will cancel the mixed term. They hold in
\eqref{e:sphere} as well, with $A=(DP,0)$, $\nu=(0,1)$,
$W=\Nf(b)y$ and $\tau=0$.

\subsection{Block estimates}
In either parametrization $a=r$. Write
\[
 B=A\tr g_0 A+\nu\nu\tr
  =\begin{cases}
       \diag(G,1)&\text{on the sphere},\\
       G+\nu\nu\tr&\text{in the ball}.
    \end{cases}
\]
The matrices $B$ and $B^{-1}$ are uniformly bounded and $B$ is positive
definite. For a horizontal vector $v$ put $H_v=Av+(\nu\tr v)W$.
Then
\[
   D_qT[v]=H_v+rD_qW[v],\qquad D_yT[w]=rD_yW[w].
\]
Expanding the scalar product and using \eqref{e:ortho} gives
\[
 \ip{H_v}{H_{v'}}_0
 =\ip{Av}{Av'}_0+(\nu\tr v)(\nu\tr v')(-2\tau+1+2\tau)
 =v\tr Bv'.
\]
Differentiation of the same two identities in the fiber direction
$w$ gives
\begin{equation}\label{e:cancel}
 \ip{H_v}{D_yW[w]}_0
     =-(\nu\tr v)D_y\tau[w]+(\nu\tr v)D_y\tau[w]=0 .
\end{equation}

Let $\xi$ consist of the entries of $q,A,\nu,\Nf$ and, in the ball,
$X,\kappa$. Its components are bounded definable $C^1$ germs. Put
$R(v)=\sum_j|D\xi_j[v]|$. The partial derivatives of $\tau$ in
$\kappa,y$ in \eqref{e:ball} are bounded. Consequently
\begin{equation}\label{e:metricTests}
 \begin{gathered}
   |v|+\norm{DA[v]}+|D\nu[v]|+|D_qW[v]|\lesssim R(v),
       \qquad rR(v)\le o(1)|v|,\\
             D_yW=\Nf+o(1).
 \end{gathered}
\end{equation}
The middle estimate follows from Lemma~\ref{l:scale}. In the spherical
case we restrict $D_yW$ to the tangent space throughout.

\begin{lemma}\label{l:metric}
Write $\widehat g=(DT)\tr g(T)DT$ in blocks relative to $q,y$.
For every horizontal vector $v$ and fiber vector $w$,
\begin{equation}\label{e:metric}
 \begin{aligned}
 |(\widehat g_{qq}-B)v|&\le CrR(v),&
       |\widehat g_{yq}v|&\le Cr^2 R(v),\\
 |\widehat g_{qy}w|&\le o(r)|w|,&
       |(\widehat g_{yy}-r^2\id)w|&\le o(r^2)|w|.
 \end{aligned}
\end{equation}
In particular $\widehat g((v,w),(v,w))\asymp |v|^2+r^2|w|^2$.
\end{lemma}

\begin{proof}
The difference $g(T)-g_0$ is $O(r)$. By \eqref{e:cancel},
\begin{align*}
 \widehat g((v,0),(0,w))
 &= r^2\ip{D_qW[v]}{D_yW[w]}_0\\
 &\quad +r(g(T)-g_0)(D_qT[v],D_yW[w]).
\end{align*}
This is $O(r^2 R(v)|w|)$, and transposition gives the estimate for
$\widehat g_{qy}$ by \eqref{e:metricTests}. The vertical estimate follows
from $(D_yW)\tr g_0D_yW=\id+o(1)$.

In the horizontal block the point is to obtain $R(v)|v'|$ in the
error, even for the term $\ip{H_v}{D_qW[v']}_0$ in which $v'$ is the
direction of differentiation. Differentiate the two relations
\eqref{e:ortho} along $v'$. The terms involving $D_q\tau[v']$ cancel,
giving
\begin{align*}
 \ip{H_v}{D_qW[v']}_0
     ={}&-\ip{DA[v']v}{W}_0-\tau\, D\nu[v']\tr v\\
        &-Dg_0[v'](Av,W)
           -\tfrac12(\nu\tr v)Dg_0[v'](W,W).
\end{align*}
By symmetry of second derivatives,
$DA[v']v=DA[v]v'$ and $D\nu[v']\tr v=D\nu[v]\tr v'$.
The last two terms are $O(|v||v'|)$, so the required bound follows.
The other terms contain $rD_qW[v]$ or $g(T)-g_0$ and are
$O(rR(v)|v'|)$ directly. Finally, dividing the vertical rows and columns
by $r$ gives $\diag(B,\id)+o(1)$, which is uniformly positive definite.
\end{proof}

\subsection{The velocity estimates}
Put $F=f\circ T$ and define
\[
          d=a^{-2}|\nabla_yF|,\qquad
          V_\xi=R(\dot q)=\sum_j\left|\dt\xi_j(q(t))\right|.
\]
Here $\nabla_y$ is the Euclidean gradient on the ball and the spherical
gradient on the sphere. In the ball the gradient is computed using
the extension of \eqref{e:ball} across the boundary. Evaluating
\eqref{e:local} on $DT(v,w)$ yields
\[
 \begin{pmatrix}\widehat g_{qq}&\widehat g_{qy}\\
                \widehat g_{yq}&\widehat g_{yy}\end{pmatrix}
 \binom{\dot q}{\dot y}=-\binom{D_qF}{\nabla_yF}.
\]
By \eqref{e:metric},
\[
 \begin{aligned}
  |\dot q+B^{-1}D_qF|&\le Ca V_\xi+o(a)|\dot y|,\\
  |\dot y+a^{-2}\nabla_yF|&\le C V_\xi+o(1)|\dot y|.
 \end{aligned}
\]
The second line gives $|\dot y|\le 2d+CV_\xi$ after restriction to a
smaller open set. Substituting in both inequalities and restricting
once more, we obtain a fixed $C_*>0$ such that
\begin{equation}\label{e:motion}
 \begin{aligned}
  |\dot q+B^{-1}D_qF|&\le C_*a(d+V_\xi),\\
  |\dot y+a^{-2}\nabla_yF|&\le \tfrac18d+C_*V_\xi .
 \end{aligned}
\end{equation}
The same $C_*$ works for all velocities arising from the gradient
equation in the given coordinate neighborhood.

\subsection{Inverting the ball coordinates}
The centers in \eqref{e:normal} and \eqref{e:ball} need not coincide.
We record their relation, including the exact equality on the sphere.

\begin{lemma}\label{l:branch}
Let $h$ be as in \eqref{e:ball} and fix $0<M_0<M$. At all sufficiently
large times for which $\rho(t)\le M_0h(b(t))$, there is a choice of
$(z,y)$ with $x(t)=T(z,y)$, locally given by a $C^1$ inverse, such that
\begin{equation}\label{e:branch}
 z-b=o(h(b)),\qquad z\to\bq,\qquad y=u/h(b)+o(1).
\end{equation}
When $\rho=h(b)$ one has exactly $z=b$ and $y=u/h(b)$.
\end{lemma}

\begin{proof}
Put $y_0=u/h(b)$ and $z=b+h(b)\zeta$. For every fixed open
$D'\in\bq$, the ball $|\zeta|\le1$ maps into $D'$ for all sufficiently
large $t$, by \eqref{e:smallh} for $\partial D'$. Thus bounds along
$\bq$ may be used uniformly on this ball. Since $Dh=o(1)$,
\[
 h(z)/h(b)=1+o(1),\qquad A(z)-A(b)=o(1),\qquad
                  \Nf(z)-\Nf(b)=o(1).
\]
The last two estimates follow by integrating the bounds
$h(z)(\norm{DA(z)}+\norm{D\Nf(z)})=o(1)$ along the segment.
For $|\zeta|\le1$ and $|y|\le M$ it follows that
\[
  \mathcal T_b(\zeta,y)
     :=\frac{T(b+h(b)\zeta,y)-P(b)}{h(b)}
     =A(b)\zeta+\Nf(b)y+o_{C^1}(1).
\]
Indeed the two derivative blocks are $A(z)+W\nu\tr+h(z)D_zW$
and $h(z)D_yW/h(b)$, and the value at $(0,0)$ is $o(1)$.

Let $J_b=(A(b),\Nf(b))$ and choose $0<\delta<\min(1,M-M_0)$.
On the closed ball of radius $\delta$ about $(0,y_0)$ the map
\[
             w\longmapsto w+J_b^{-1}\big(\Nf(b)y_0-\mathcal T_b(w)\big)
\]
has derivative $o(1)$ and moves its center by $o(1)$. Its unique
fixed point has distance $o(1)$ from the center, in particular less
than $\delta/2$. At each such time the inverse function theorem gives
a local inverse to $T$. At nearby times this inverse, expressed in
the moving scaled coordinates, still lies within distance $\delta$
of the moving center. Uniqueness in that ball identifies it with the
chosen branch. This proves \eqref{e:branch}, including $z\to\bq$
by the observation at the start of the proof. When $|y_0|=1$, the
point $(0,y_0)$ itself solves the equation by \eqref{e:ball}.
\end{proof}

\section{Separating levels of the potential}\label{sec:levels}

The spherical and ball equations will now be treated together.
Fix one of the pairs $(q,a)$ in \eqref{e:two} with its indicated
ultrafilter. Let $Y$ be the corresponding sphere or closed ball,
$F(q,y)$ a definable $C^1$ function, and $B(q)$ a continuous definable
positive definite symmetric matrix, with $B$ and $B^{-1}$ uniformly
bounded. On a ball $F$ is $C^1$ on a neighborhood of the fiber.
Fix also a finite list $\xi$ of bounded definable $C^1$ germs in $q$
and a constant $C_*>0$. We consider $C^1$ curves in the parameter
domain times $Y$ satisfying \eqref{e:motion} with these fixed data,
where $d=a^{-2}|\nabla_yF|$ and $V_\xi=\sum_j|D\xi_j[\dot q]|$.
All neighborhoods of the parameter below are definable open members
of the chosen ultrafilter. In particular they are chosen independently
of the curve.

Our aim is to divide the range of $F$ into finitely many intervals
with moving endpoints. A trajectory can cross a common endpoint in
only one direction. Within each interval we shall compare the
variation of functions of $q$ with their derivatives along a single
vector field on the base.

\subsection{Selection on the fibers}
For fixed $q$ and $z\in F(q,Y)$ choose, definably, a point $v(q,z)$
where $|\nabla_y F|$ is least subject to $F(q,y)=z$. Such a point
exists by compactness. After restriction in $q$ there are definable
$C^1$ functions
\begin{equation}\label{e:values}
 c_0(q)<\cdots<c_N(q),\qquad
 c_0(q)=\min_Y F(q,\cdot),\qquad c_N(q)=\max_Y F(q,\cdot)
\end{equation}
with the following properties. Each open strip $c_i(q)<z<c_{i+1}(q)$
is either disjoint from the range or entirely in the range. In a
strip of the second kind $v$ is $C^1$ in $(q,z)$. Each component
$v_\nu$ is monotone in $z$ with a fixed sense of monotonicity on the
strip, and $|\partial_z v_\nu|$ is monotone in $z$ as well.

Indeed, decompose the domain of $v$ over the $q$-space, including all
endpoints of the range and all isolated values. Use a $C^2$ cell
decomposition for $v$ and refine it by the signs of the first and
second derivatives of its components in $z$. The ultrafilter selects
an open cell in the base. Order the graphs over this cell, remove
repetitions and retain those between the two extrema, including the
extrema themselves. This gives \eqref{e:values}.
In particular the numbers of functions and strips are fixed. We allow
$N=0$.

If $z=F(q,y)$ lies in an open strip then
\begin{equation}\label{e:levelgrad}
 1=\ip{\nabla_y F(q,v(q,z))}{\partial_z v(q,z)}
       \le |\nabla_y F(q,y)|\sum_\nu|\partial_zv_\nu(q,z)|.
\end{equation}
Set $s=\min(z-c_i,c_{i+1}-z)$. For each $\nu$ there is a one-sided
interval of length $s/2$ starting at $z$ on which $|\partial_zv_\nu|$
is at least its value at $z$. The mean value theorem gives
$(s/2)|\partial_zv_\nu(q,z)|\le 2\sup_Y|y|$. We have proved
\begin{equation}\label{e:near}
       \min_j |F(q,y)-c_j(q)|\le C|\nabla_yF(q,y)|=Ca^2d .
\end{equation}
The estimate is automatic at the values $c_i$. It applies also when
the fiber is a zero-dimensional sphere.

\subsection{Grouping the reference values}
Associate to $c_j$ the horizontal vector field
\[
             L_j=-B^{-1}Dc_j,\qquad L_j\varphi=D\varphi[L_j].
\]
The graphs $c_j(q)$ need not be crossed in a prescribed direction.
To insert a level in the gap $\Delta_i=c_{i+1}-c_i$ we will require
$L_j\varphi=o(\Delta_i/a^2)$ for every bounded definable germ
$\varphi$ and for the indices $j$ in the block to be split. If this
fails for a largest gap, the same comparison gives a bound on the
width of the block.

Start with the block of indices $\{0,\ldots,N\}$. For a consecutive
block $J=\{l,\ldots,s\}$ write
\[
    w=\frac{c_s-c_l}{a^2},\qquad
    \Delta_i=c_{i+1}-c_i,\qquad w_i=\Delta_i/a^2\quad(l\le i<s).
\]
If $l<s$ and $j,j'\in J$, apply \eqref{e:scale} to $c_j-c_{j'}$
to obtain
\begin{align}
 |L_j-L_{j'}|&\lesssim |c_j-c_{j'}|/a\le aw,\notag\\
 |(L_j-L_{j'})\varphi|&=o(w) &&(\varphi\text{ bounded and definable}),\label{e:ldiff}\\
 \big|(L_j-L_{j'})\log|\psi|\big|&\lesssim_\psi w
              &&(\psi\text{ a nonzero definable germ}).\notag
\end{align}
For the second line use $a\norm{D\varphi}=o(1)$ and for the third
use $a\norm{D\psi}\lesssim|\psi|$. The germ $\psi$ is nonvanishing on
a sufficiently small parameter neighborhood.

Stop if $J$ is a singleton or if, for some bounded definable germ
$\varphi_*$ and some $j\in J$,
\begin{equation}\label{e:stop}
                         w\lesssim |L_j\varphi_*|.
\end{equation}
In the latter case \eqref{e:ldiff} gives \eqref{e:stop} with the
same $\varphi_*$ at every index in $J$. Otherwise the limit of
$|L_j\varphi|/w$ is zero for each bounded definable $\varphi$ and
each $j\in J$. Choose a largest gap $\Delta_i$ in $J$ and split
between $i$ and $i+1$. Apply the rule to both resulting blocks.
There are only finitely many steps, and the choice of a largest gap
is fixed by finitely many comparisons. At each split $w\le Nw_i$,
so that
\begin{equation}\label{e:split}
 L_j\varphi=o(w_i),\qquad
 \big|(L_j-L_{j'})\log|\psi|\big|\lesssim_\psi w_i
                       \qquad(j,j'\in J).
\end{equation}
Here $J$ is the \emph{whole block just before the split}. In
particular \eqref{e:split} holds for representatives of any two
final groups separated for the first time at this step.

The terminal blocks will be called groups. For each index $i$ at
which a split was made, choose $\beta_i\in[1/3,2/3]$ and put
\begin{equation}\label{e:sep}
      m_i=c_i+\beta_i\Delta_i,\qquad
      L_m=-B^{-1}Dm_i=(1-\beta_i)L_i+\beta_i L_{i+1}.
\end{equation}
The levels $m_i$ divide the range into the corresponding groups.
A value equal to $m_i$ is assigned to the lower group. The groups of
indices are independent of the choices of $\beta_i$.

\begin{lemma}\label{l:cross}
For each choice of the $\beta_i$ there are a parameter neighborhood
$U_0$ and a $c>0$ such that along every curve satisfying
\eqref{e:motion} with the fixed $\xi,C_*$, at every split $i$,
\[
       q\in U_0,\quad F=m_i
       \quad\Longrightarrow\quad
       d\ge c w_i>0,\qquad \dt(F-m_i)<0 .
\]
\end{lemma}

\begin{proof}
At a zero of $H=F-m_i$ the distance from $F$ to every $c_j$ is at
least $\Delta_i/3$. In succession \eqref{e:near}, \eqref{e:par} for
$H$, and the first line of \eqref{e:motion} give
\[
 \Delta_i/3\le Ca^2d,\quad
 a|D_qH|\le C a^2d,\quad
 |\dot q-L_m|\le C_*a(d+V_\xi)+\norm{B^{-1}}|D_qH|
                   \lesssim a(d+V_\xi).
\]
Adjoin to $\xi$ the functions supplied by \eqref{e:zero} for $H$,
calling the resulting list $\eta$. Write
$V_\eta=\sum_\nu |D\eta_\nu[\dot q]|$. By \eqref{e:split}
and the second estimate in \eqref{e:scale},
\[
 V_\xi\le V_\eta
 \le \sum_\nu|L_m\eta_\nu|+\sum_\nu\norm{D\eta_\nu}|\dot q-L_m|
 \le o(w_i)+o(1)(d+V_\xi).
\]
Thus $V_\eta=o(d)$ at these zeros. Now \eqref{e:zero} and the
second line of \eqref{e:motion} imply
\[
 \dot H=D_qH[\dot q]+D_yF[\dot y]
     \le|\nabla_yF|\big(CV_\eta-\tfrac78 d+C_*V_\xi\big)<0 .
\]
The restrictions used here are finite in number and apply to all the
indicated curves.
\end{proof}

On any interval with $q\in U_0$ each $F-m_i$ has at most one zero.
Indeed the function is positive immediately to the left of each zero
and negative immediately to its right, whenever the respective side
is in the interval. If there were two zeros, the component of the
negative set starting at the first would end at a zero approached
from below. Thus a trajectory passes through the groups in decreasing
order.

\section{Length in a compact fiber}\label{sec:length}

Fix one representative index $j$ in each group of
Section~\ref{sec:levels}. The following estimate will be used twice.
In the ball we need the length bound. On the sphere we shall also
need the error bound for logarithmic increments, on intervals with
both endpoints free.

\begin{proposition}\label{p:length}
Keep $F,B,\xi,C_*$ and the $\beta_i$ fixed as above. Given a
finite family of nonzero definable germs $\psi(q)$, there are a
parameter neighborhood $U\subset U_0$ and constants $K,K_\psi>0$
with the following property. Let $(q,y)$ be any $C^1$ curve satisfying
\eqref{e:motion} on a compact interval $I$ with $q(I)\subset U$.
If $F(q(t),y(t))$ stays in one group with representative $j$, then
\begin{equation}\label{e:length}
 \int_I|\dot y|\,\dd t\le K,\qquad
 \int_I\left|\dt\log|\psi(q(t))|-(L_j\log|\psi|)(q(t))\right|
                                         \,\dd t\le K_\psi .
\end{equation}
In particular, if the parameter tends to the chosen ultrafilter on
a tail where \eqref{e:motion} holds, then $y(t)$ has finite length
on a tail and converges.
\end{proposition}

\begin{proof}
Fix a group $J$, write $L=L_j$, and let $w$ be its width divided
by $a^2$ as in Section~\ref{sec:levels}. All bounds in this proof
hold after restrictions in the parameter only.

\medskip
\noindent\emph{Variation of functions of the base.}
By \eqref{e:near} there is a reference value within $Ca^2d$ of $F$.
If the nearest value lies outside $J$, the intervening separating
level is in the middle third of its gap. Thus the endpoint in $J$
is at most twice as far from $F$ as the other endpoint. Moving from
that value to $c_j$ costs at most $a^2w$. Hence
\[
       |F-c_j|\lesssim a^2(d+w),\qquad
       a|D_q(F-c_j)|\lesssim |F-c_j|+a^2d\lesssim a^2(d+w)
\]
by \eqref{e:par}. In view of \eqref{e:motion},
\begin{equation}\label{e:approx}
 |\dot q-L|\le|\dot q+B^{-1}D_qF|+\norm{B^{-1}}|D_q(F-c_j)|
                  \lesssim a(d+w+V_\xi).
\end{equation}

Let $\mathcal G$ be any finite list of bounded definable $C^1$ germs
containing the components of $\xi$ and the function $\varphi_*$ in
\eqref{e:stop}. For a singleton take $\varphi_*=w=0$. Each
$L\varphi$, $\varphi\in\mathcal G$, has constant sign
$\sigma_\varphi$ on a common parameter neighborhood. Put
\[
 \begin{aligned}
  S&=\sum_{\varphi\in\mathcal G}|L\varphi|,&
  V&=\sum_{\varphi\in\mathcal G}|\dot\varphi|,\\
  D&=\sum_{\varphi\in\mathcal G}|\dot\varphi-L\varphi|,&
  \Phi&=\sum_{\varphi\in\mathcal G}\sigma_\varphi\varphi ,
 \end{aligned}
\]
where $\dot\varphi=D\varphi[\dot q]$. Then
\[
     w\lesssim S,\qquad V_\xi\le V\le S+D,\qquad
                         \dot\Phi\ge S-D.
\]
By \eqref{e:approx} and \eqref{e:scale},
\[
 D\le\sum_{\varphi\in\mathcal G}\norm{D\varphi}|\dot q-L|
       \le o(1)(d+w+V_\xi)\le o(1)(d+S+D).
\]
Absorbing the last term shows that for every sufficiently small
$\delta>0$ we may arrange
\begin{equation}\label{e:variation}
            V\le 2S+\delta d,\qquad
            \dot\Phi\ge S/2-\delta d .
\end{equation}
In particular, on $I=[t_0,t_1]$,
\[
 \int_I V\,\dd t\le
       4\big(\Phi(q(t_1))-\Phi(q(t_0))\big)+5\delta\int_I d\,\dd t .
\]
The first term is bounded and the coefficient of the last integral
can be made arbitrarily small. To estimate that integral we construct
a second bounded function $W$ satisfying $\dot W\le-cd+CS$ off the
reference levels. At times of contact we use a one-sided comparison.

\medskip
\noindent\emph{Change of the potential.}
As in the one-parameter problem of spherical length
\cite[Lemma~3.5 and Proposition~5.3]{DJK}, it is useful to change
the potential separately in the intervals between reference values.
Here we must also estimate derivatives with respect to all components
of $q$.

Use the minimizing section $v(q,z)$ of \eqref{e:levelgrad}. In each
attained open strip $c_i<z<c_{i+1}$ put
\[
    P_i(q,z)=\sum_\nu |v_\nu(q,z)-v_\nu(q,c_i(q)+)|.
\]
Extend this function to the left by zero and to the right by its
total increment on the strip, using the one-sided limits at the
endpoints. In a gap of the range put $P_i=0$ identically. The
boundedness and monotonicity of the components give uniform bounds
for the $P_i$. Define
\begin{equation}\label{e:psi}
           \Psi(q,z)=\frac{z-c_0(q)}{1+c_N(q)-c_0(q)}
                        +\sum_{i=0}^{N-1}P_i(q,z).
\end{equation}
For each $q$ this is a strictly increasing bijection of the line.
The linear term ensures strict increase also across gaps. On
$c_0\le z\le c_N$ we have $0\le\Psi\le C$.

The one-sided limits in the construction are definable functions
of $q$ and may be taken $C^1$ on a common open base. On each open
strip the absolute values in $P_i$ can be replaced by fixed signs
by the choice of the monotonicity directions. Thus \eqref{e:psi}
defines a $C^1$ function on each such strip. At a point $(q_0,c_i(q_0))$ one obtains joint
continuity by bounding $\Psi(q,z)$ between its values on two
continuous sections in the adjacent strips and then letting their
heights at $q_0$ tend to $c_i(q_0)$. At the extremes one can use the
linear extension on the outer side.

Write $A=\partial_z\Psi$. On an attained open strip,
\[
    A(q,z)\ge\sum_\nu|\partial_zv_\nu(q,z)|,\qquad
    A(q,F)|\nabla_yF|\ge1
\]
by \eqref{e:levelgrad}. For $U_1(q,y)=\Psi(q,F(q,y))$ and
$\zeta=a^2A(q,F)$ this reads
\begin{equation}\label{e:steep}
             \nabla_y U_1=A\nabla_y F,\qquad
             |\nabla_y U_1|=\zeta d\ge1 .
\end{equation}
Apply \eqref{e:dir} to $U_1$ on the open strips. Fix the list
$\mathcal G_0$ consisting of the functions so obtained, the entries
of $\xi$ and $\varphi_*$. Write
$B_0=\sum_{\varphi\in\mathcal G_0}|L\varphi|$.
By \eqref{e:variation} applied to this list,
$w+V_\xi\le CB_0+o(1)d$. It follows from \eqref{e:dir},
\eqref{e:bounded}, \eqref{e:approx} and \eqref{e:motion} that
\begin{align*}
 |D_q U_1[L]|&\le C(1+\zeta d)B_0,\\
 |D_q U_1[\dot q-L]|&\le o(1)(1+\zeta d)(d+w+V_\xi),\\
 D_yU_1[\dot y]&\le\zeta d(-\tfrac78 d+C_*V_\xi).
\end{align*}
Since $1+\zeta d\le2\zeta d$, a further restriction gives
\begin{equation}\label{e:U}
                  \dot U_1\le\zeta d(-d/2+CB_0).
\end{equation}

\medskip
\noindent\emph{A bounded primitive.}
The factor $\zeta d$ in \eqref{e:U} helps where $d$ is large
compared with $B_0$. Elsewhere it may multiply a positive quantity
by an unbounded factor. We make a second change of variable, dividing
the derivative by $\max(1,\zeta B_0)$. More precisely we seek a
definable $\Omega(q,s)$ on
$0\le s\le\Psi(q,c_N(q))$ with $\Omega(q,0)=0$ and
\begin{equation}\label{e:primitive}
   \partial_s\Omega(q,\Psi(q,z))
          =\frac{1}{\max(1,a^2 B_0 A(q,z))}
                       \quad(c_i<z<c_{i+1}).
\end{equation}
Definable functions need not have definable primitives. In the
present case the inverse of $\Psi$ provides one on the part of each
strip where the denominator exceeds one.

Put $b_0=a^2B_0$. By restricting the parameter neighborhood we may
assume either $b_0=0$ identically or $b_0>0$ and $b_0$ is $C^1$.
In the first case take $\Omega(q,s)=s$. In the second let $Z(q,s)$
denote the inverse of $z\mapsto\Psi(q,z)$. The inverse is jointly
continuous by strict monotonicity and continuity of $\Psi$. Between
consecutive $s_i(q)=\Psi(q,c_i(q))$ it is $C^1$ and $Z_s=1/A$,
evaluated at $z=Z(q,s)$. The desired derivative is
$\min(1,Z_s/b_0)$. Subdivide each strip by the sign of $Z_s-b_0$.
We may take the finitely many dividing functions and their images
under $Z$ to be $C^1$ on an open base. Starting at $s=0$, define
successively on each substrip with left endpoint $\theta(q)$
\[
 \Omega(q,s)-\Omega(q,\theta(q))=
 \begin{cases}
    s-\theta(q),& Z_s\ge b_0,\\[2pt]
    \big(Z(q,s)-Z(q,\theta(q))\big)/b_0,& Z_s<b_0 .
 \end{cases}
\]
Use endpoint values by continuity. At any new dividing graph the
two formulas match in value and in vertical derivative. Differentiating
their common restriction to the graph shows equality of horizontal
derivatives there as well. Hence $\Omega$ is $C^1$ between the
original graphs $s_i$ and satisfies \eqref{e:primitive}. On the full
interval $0\le\Omega(q,s)\le s$ and
\[
       |\Omega(q,s)-\Omega(q,s_i(q))|\le |s-s_i(q)|.
\]
The endpoint functions $W_i(q)=\Omega(q,s_i(q))$ are definable and
may be taken $C^1$ on a common open base. The last inequality now
gives joint continuity also at the original graphs. If $N=0$ the
domain in $s$ consists of $0$ alone and we take $\Omega(q,0)=0$.

Set $W(t)=\Omega(q(t),U_1(q(t),y(t)))$. To use \eqref{e:primitive}
write $R=\max(1,\zeta B_0)$ and $C_1=(C+1/8)^2$, with $C$ as in
\eqref{e:U}. Since $\zeta B_0\le R\le1+\zeta B_0$, on an open strip
\begin{align*}
 &(-d/8+C_1B_0)R-\zeta d(-d/2+CB_0)\\
 &\qquad\ge
   \zeta\big(d/2-(C+1/8)B_0\big)^2
                +(d/4)(\zeta d-1/2)\ge0 .
\end{align*}
The last inequality uses \eqref{e:steep}. Thus $\dot U_1/R\le-d/8+C_1B_0$.

We now enlarge $\mathcal G_0$ once, leaving $B_0$ unchanged. Include
all $W_i$, the functions from \eqref{e:dir} for $\Omega$ on the open
strips, and the functions from \eqref{e:zero} for each $F-c_i$.
Use $V,S,\Phi$ for this enlarged list. The derivative bound
$|\partial_s\Omega|\le1$ gives $|D_q\Omega[\dot q]|\le CV$ by
\eqref{e:dir}. As $B_0\le S$, we obtain
\begin{equation}\label{e:W}
       \dot W=\dot U_1/R+D_q\Omega[\dot q]
          \le -d/8+C_1 S+CV\le-d/16+C_2 S
\end{equation}
off the reference levels. In the last inequality we used
\eqref{e:variation} with $\delta$ sufficiently small. The constant
$C_2$ can be held fixed as $\delta$ decreases.

\medskip
\noindent\emph{Times of contact.}
We have not assumed that a reference level is crossed only finitely
often. Put $E_i=\{t\in I:F(q(t),y(t))=c_i(q(t))\}$. Suppose that
$t\in E_i$ is a limit of points of $E_i$ from the right. Then
$H=F-c_i$ has time derivative zero at $t$. By \eqref{e:zero} and
\eqref{e:motion},
\[
  0=\dot H\le|\nabla_yF|\big(-\tfrac78 d+CV\big).
\]
If the gradient factor vanishes, $d=0$. Otherwise we may divide by
it. In either case $d\le CV\le C'(S+\delta d)$, whence $d\lesssim S$
upon decreasing $\delta$. Since $W=W_i(q(t))$ on $E_i$, taking
difference quotients along the sequence of contacts gives
\begin{equation}\label{e:contact}
 \underline D_+W(t):=\liminf_{h\downarrow0}\frac{W(t+h)-W(t)}h
 \le \dt W_i(q(t))\le V\le-d/16+C_2 S .
\end{equation}
Here we increased $C_2$ if necessary.

\medskip
\noindent\emph{Comparison on a time interval.}
Set $\alpha=1/16$, take $C_2\ge1$ and choose
$\delta\le\alpha/(8C_2)$ in \eqref{e:variation}. For
$I=[t_0,t_1]$ let
\[
     P_0(t)=4C_2\Phi(q(t))
          -\frac{\alpha}{2}\int_{t_0}^t(d+S)\,\dd s .
\]
The integrand is continuous, and
\[
     P_0'\ge 2C_2S-\tfrac{\alpha}{2}d-\tfrac{\alpha}{2}(d+S)
                  \ge-\alpha d+C_2S .
\]
It follows from \eqref{e:W} that $W-P_0$ is nonincreasing on open
intervals disjoint from $E=\bigcup_i E_i$. A right accumulation point
of $E$ belongs to some $E_i$ and is a right accumulation point of
that $E_i$, since the union is finite and the sets are closed. At
such a point use \eqref{e:contact}. At a point isolated in $E$ on
the right use continuity and monotonicity on the adjoining interval.
Thus $\underline D_+(W-P_0)\le0$ everywhere on $[t_0,t_1)$.

A continuous function $Z$ satisfying this one-sided inequality is
nonincreasing. Otherwise there are $a'<b'$ and $\eps>0$ such that
$Z(b')-\eps b'>Z(a')-\eps a'$. The function $Z(t)-\eps t$ attains
its minimum on $[a',b']$ at a point strictly before $b'$, where its
lower right derivative must be nonnegative, a contradiction. Applying
this observation to $W-P_0$ gives
\begin{equation}\label{e:integral}
 \frac\alpha2\int_I(d+S)\,\dd t
   \le W(t_0)-W(t_1)+4C_2\big(\Phi(q(t_1))-\Phi(q(t_0))\big)\le C.
\end{equation}
Only endpoint values of bounded functions occur on the right.
By \eqref{e:motion}, \eqref{e:stop} and \eqref{e:variation},
$|\dot y|+w+V_\xi\lesssim d+S$. Hence \eqref{e:integral} gives
\[
           \int_I\big(d+w+V_\xi+|\dot y|\big)\,\dd t\le C .
\]
Finally, by \eqref{e:scale} and \eqref{e:approx},
\[
 \left|\dt\log|\psi(q(t))|-L\log|\psi|\right|
     \le\frac{\norm{D\psi}}{|\psi|}|\dot q-L|
     \le C_\psi(d+w+V_\xi).
\]
Integration proves \eqref{e:length}. Since there are finitely many
groups and finitely many prescribed germs, we may intersect all the
parameter neighborhoods used above and take the largest of the bounds
for each estimate.

If the parameter tends to the chosen ultrafilter, it stays in $U$
on a tail. By Lemma~\ref{l:cross} the group is constant after a further
restriction of the tail. Applying \eqref{e:length} on $[T,t_1]$ with
fixed $T$ and arbitrary $t_1>T$ gives
$\int_T^\infty|\dot y|\,\dd t<\infty$. In particular $y(t)$ is Cauchy.
\end{proof}

\section{Selection of a comparison radius}\label{sec:radius}

We return to the curve \eqref{e:normal}. Suppose that
\eqref{e:comparable} holds. Take $M>1$ and $M_0$ with
\[
             \limsup_{t\to\infty}\rho(t)/h(b(t))<M_0<M .
\]
By \eqref{e:smallh} and Lemma~\ref{l:branch}, on a whole tail we have
\[
   x=T(z,y),\qquad z\to\bq,\qquad
                   y=u/h(b)+o(1),\qquad |y|\le M .
\]
Take $q=z$ and $a=h(z)$ in \eqref{e:motion}. Proposition~\ref{p:length}
gives finite length for $y$ on a tail. Hence $u/h(b)$ has a limit
$v$, and $|v|=\limsup\rho/h(b)>0$. In particular $\rho$ is eventually
positive. This contradicts Proposition~\ref{p:normal}(i).

We are left with \eqref{e:classes}. For the moment assume
$\Lo\ne\varnothing$. Given $l\in\Lo$, we seek a radius $h\in\Lo$
above $l$ for which we can use the estimates on the spheres whenever
$\rho\ge h(b)$. We must also impose conditions on the derivative
of $h$, since the extension into the balls depends on this derivative.
We shall choose $h$ from a family of products of fixed functions
raised to real powers.

\subsection{Orders of definable germs}
Two positive germs at $\bq$ have the same order if their ratio has
a limit in $(0,\infty)$, or equivalently if they are comparable
under $\asymp$. We order these classes by eventual size, so that
$g$ has smaller order than $h$ if $g=o(h)$. This is a total order.

\begin{lemma}\label{l:orders}
There exist positive definable $C^2$ germs $\chi_1,\ldots,\chi_k$
at $\bq$ such that every positive definable germ is comparable to
some
\begin{equation}\label{e:monomial}
             H_\lambda(b)=\prod_{\mu=1}^k\chi_\mu(b)^{\lambda_\mu},
                     \qquad \lambda\in\R^k .
\end{equation}
Moreover, if $G(b,\eta)$ is jointly definable, the nonzero germs
$|G(\cdot,\eta)|$, for all fixed parameter tuples $\eta$, represent
only finitely many orders.
\end{lemma}

\begin{proof}
For $k=0$ every positive germ is constant and comparable to $1$.
Suppose $k\ge1$ and write $b=(b',s)$,
$b'\in\R^{k-1}$. The image of $\bq$ under projection onto $b'$ is
full-dimensional since $\dim(E\times\R)=\dim E+1$ for nonempty
definable $E$. Assume both assertions for that projection.

By \eqref{e:prep}, each positive germ $h$ satisfies
\[
      h(b',s)\asymp A(b')|s-\theta(b')|^\alpha,\qquad A>0 .
\]
If each distance $|s-\theta(b')|$ is comparable to a positive germ
in $b'$ alone, the induction hypothesis suffices. Otherwise choose
$\chi_k=|s-\theta_0(b')|$ whose order is not represented on the
smaller base. For another center $\theta$, either the two
centers agree as germs or the nonzero ratio
$|\theta-\theta_0|/|s-\theta_0|$ tends to zero or infinity. In both
cases
\[
        |s-\theta|\sim\max\{|s-\theta_0|,|\theta-\theta_0|\},
\]
where $\sim$ denotes ratio tending to one. Thus the first assertion
follows by adjoining at most one factor. We may use $1$ for a
superfluous factor and take all representatives $C^2$ by full dimension.

For the second assertion apply \eqref{e:prep} with parameters
$(b',\eta)$. For each fixed $\eta$, choose a member of the finite
cover whose $\eta$-slice belongs to $\bq$. Group these parameters
according to the chosen member. Within any one group the nonzero
germs have the form, up to comparability,
\[
         |A(b',\eta)|\,d_\eta^\alpha,\qquad
         d_\eta=|s-\theta(b',\eta)|.
\]
The exponent is fixed on this piece. For each fixed $\eta$ the
graph of the center has lower dimension, so $d_\eta$ is a positive
germ. By induction the nonzero germs of $|A(b',\eta)|$ and
$|\theta(b',\eta)-\theta(b',\eta')|$ each have only finitely many
orders. If $d_{\eta'}=o(d_\eta)$, then
\[
 d_\eta-d_{\eta'}\le|\theta(b',\eta)-\theta(b',\eta')|
                       \le d_\eta+d_{\eta'} .
\]
Thus every order of $d_\eta$ other than a possible least one occurs
among the differences of centers. Finiteness follows by taking
the union over the finitely many members of the cover.
\end{proof}

Although the powers in \eqref{e:monomial} have to be fixed in order
to define $H_\lambda$, its logarithmic differential
\begin{equation}\label{e:logh}
        \ell_\lambda=D\log H_\lambda
             =\sum_{\mu=1}^k\lambda_\mu\,D\chi_\mu/\chi_\mu
\end{equation}
is jointly definable in $(b,\lambda)$. This distinction permits the
choice of $\lambda$ in the next proposition.

\begin{proposition}\label{p:transfer}
Let $l\in\Lo$ and let $\mathcal E$ be a finite family of definable
subsets of $\R^k\times\R\times\R^k$. There exist $\lambda\in\R^k$
and $C>0$ such that $h=CH_\lambda$ belongs to $\Lo$, $h>l$ along
$\bq$, and, simultaneously for each $E\in\mathcal E$ with
$E_\lambda=\{(b,r):(b,r,\lambda)\in E\}\in\bp$,
\begin{equation}\label{e:transfer}
 \begin{aligned}
   &(z,h(z))\in E_\lambda &&\text{along }\bq,\\
   &\rho(t)\ge h(b(t))\ \Longrightarrow\
       (b(t),\rho(t))\in E_\lambda &&\text{for all sufficiently large }t .
 \end{aligned}
\end{equation}
\end{proposition}

\begin{proof}
First subdivide in $r$ over $(b,\lambda)$ for all the sets together,
including the graphs $0,1$. For each fixed $\lambda$ the construction
of $\bp$ selects one open interval
\[
               \theta_-(b,\lambda)<r<\theta_+(b,\lambda)
\]
over a member of $\bq$. Its lower endpoint is zero or belongs to
$\Lo$, and its upper endpoint belongs to $\Up$. As $\lambda$ varies,
the choice of interval need not be definable. Nevertheless every
endpoint comes from one of finitely many \emph{jointly} definable
functions of $(b,\lambda)$. Thus all possible positive lower endpoints
together represent only finitely many orders by Lemma~\ref{l:orders}.

Adjoin the order of $l$ to this finite set and choose the largest.
By the first part of Lemma~\ref{l:orders}, choose $\lambda$ so that
$H_\lambda$ has this order. Membership in $\Lo$ is preserved by
comparability, so $H_\lambda\in\Lo$. For this particular $\lambda$
we can now take $C$ large enough to have, along $\bq$,
\[
        \max\{l,\theta_-(\cdot,\lambda)\}
                 <CH_\lambda<\theta_+(\cdot,\lambda).
\]
The upper bound holds for every fixed $C$ by separation of the two
classes. The actual radius also satisfies
$\rho(t)<\theta_+(b(t),\lambda)$ eventually. Membership in every
$E_\lambda$ is constant on the selected interval over a common member
of $\bq$, which proves both assertions of \eqref{e:transfer}.
\end{proof}

\section{Extension of separating levels to the balls}\label{sec:inside}

Apply Section~\ref{sec:levels} on the spheres \eqref{e:sphere} along
$\bp$, with $q=(b,r)$, $B=\diag(G,1)$ and
$F=f(P(b)+r\Nf(b)y)$. Take the least index in each group as its
representative. For each $j$ and fixed $\lambda\in\R^k$ set
\begin{equation}\label{e:rate}
 J_j(\lambda)=\frac{(L_j)_r}{r}-\ell_\lambda\tr(L_j)_b
             =L_j\log\left(\frac r{CH_\lambda(b)}\right).
\end{equation}
The first expression is jointly definable in $(b,r,\lambda)$
and independent of $C>0$. For $h=CH_\lambda$, the second identifies
the term to be integrated in \eqref{e:length} to estimate changes of
$\log(\rho/h(b))$.

\subsection{Which levels have to be extended?}
Fix a split at $i$. With $m_i$ as in \eqref{e:sep}, abbreviate
\[
 \Delta=c_{i+1}-c_i,\quad w=\Delta/r^2,\quad
 m=c_i+\beta\Delta,\qquad \tfrac13\le\beta\le\tfrac23 .
\]
We shall extend the separating level $m$ for those $\lambda$ for which
\begin{equation}\label{e:active}
                         |J_i(\lambda)|=O(w)\qquad\text{along }\bp .
\end{equation}
To see why these splits suffice, suppose $J_j>0$ and $J_{j'}<0$
along $\bp$ for two representatives. Consider the step at which
$j,j'$ were first separated, say between $i$ and $i+1$. All four
indices still belonged to the same block before this split. Applying
\eqref{e:split} to $r,\chi_1,\ldots,\chi_k$ gives
\begin{equation}\label{e:opposite}
 |J_i|\le |J_i-J_j|+|J_j|
         \le |J_i-J_j|+|J_j-J_{j'}|\le C_\lambda w .
\end{equation}
For any split satisfying \eqref{e:active}, the same estimates give
\begin{equation}\label{e:slowm}
 \begin{aligned}
       |J_{i+1}|&\le |J_i|+|J_{i+1}-J_i|=O(w),\\
       L_m\varphi&=(1-\beta)L_i\varphi+\beta L_{i+1}\varphi=o(w)
 \end{aligned}
\end{equation}
for every bounded definable germ $\varphi$, where $L_m=-B^{-1}Dm$.

\subsection{Differentiation along a graph of radii}
For the time being keep $(z,r)$ independent, with $z$ in place
of $b$ in \eqref{e:cut}. In the formulas for the ball take $|y|\le2$
and use
\begin{equation}\label{e:star}
 \nu=r\ell_\lambda(z),\qquad
 \iota v=(v,\nu\tr v),\qquad
 D^*U[v]=D_{(z,r)}U[\iota v]=D_zU[v]+\partial_r U\,\nu\tr v .
\end{equation}
This is differentiation along the graph $\tilde r=CH_\lambda(\tilde z)$
passing through $(z,r)$. We use this graph only to specify a tangent
space. The estimates are taken in the full $(z,r)$-space along $\bp$.

For fixed $\lambda$, Lemma~\ref{l:log} for the $\chi_\mu$ and
$r=o(d_Z)$ give $|\nu|=o(1)$. Also
\[
        D^*\nu=r\big(D\ell_\lambda+\ell_\lambda\ell_\lambda\tr\big)
\]
is symmetric. Define $T$ by \eqref{e:ball} with this $\nu$ and
write
\[
  \mathcal D=(D^*,D_y),\qquad
  \widehat g=(\mathcal D T)\tr g(T)\mathcal D T,\qquad
  \widehat F=f(T),\qquad H=\widehat F-m .
\]
The leading horizontal block of $\widehat g$ is
$B_*=G+\nu\nu\tr=\iota\tr B\iota$. Lemma~\ref{l:metric} applies to
these differentials as follows. Take the entries $\xi_\mu$ of
$(z,r),DP,\Nf,\nu,X,\kappa$ as functions of $(z,r)$ for the fixed
$\lambda$, and set
\[
                  R_*(v)=\sum_\mu |D^*\xi_\mu[v]|.
\]
They are bounded definable germs, so \eqref{e:scale} and
$\norm{\iota}\le1+|\nu|$ give $rR_*(v)\le o(1)|v|$. In the proof
of \eqref{e:metric} replace $D_q$ by $D^*$, $R$ by $R_*$ and $B$
by $B_*$. The cancellation uses precisely the symmetry of $D^*\nu$
and of $D^2P$. All four estimates therefore hold along $\bp$.

For fixed $i,\beta$, let $E_{i,\beta}$ be the set of triples
$(z,r,\lambda)$ in the common domain of these formulas with $r>0$,
$\Delta>0$, $m$ of class $C^1$ near $(z,r)$ and $G(z)$ invertible,
subject to the following further conditions. For every $|y|\le2$ the
radicand in \eqref{e:ball} must be at least $1/2$, $T$ must take
values in the coordinate box, $\widehat g$ must be invertible, and
\begin{equation}\label{e:inttest}
       H=0\quad\Longrightarrow\quad
          \mathcal D H[-\widehat g^{-1}\mathcal D\widehat F]<0 .
\end{equation}
These are pointwise definable conditions in $(z,r,\lambda)$ by
\eqref{e:logh} and \eqref{e:star}. In particular the definition of
$E_{i,\beta}$ involves no asymptotic condition on $\lambda$.

\begin{proposition}\label{p:inside}
For each split $i$ there is a finite set $\mathcal B_i\subset[1/3,2/3]$
such that, for every fixed $\lambda$ satisfying \eqref{e:active},
some $\beta\in\mathcal B_i$ satisfies
\[
          \{(z,r):(z,r,\lambda)\in E_{i,\beta}\}\in\bp .
\]
\end{proposition}

\begin{proof}
We first estimate the change in the horizontal velocity associated
to $m$ when the radius is restricted to a graph. The bound will hold
for each fixed $\beta$. We then choose $\beta$ so that the vertical
gradient admits a lower bound throughout the ball at the level $m$.

\medskip
\noindent\emph{The horizontal velocity.}
Put $V=-B_*^{-1}D^*m$. Since $BL_m=-Dm$, for every $v$,
\[
       \ip{\iota V-L_m}{\iota v}_B
                  =\ip{B_* V+D^*m}{v}=0 .
\]
Thus $\iota V$ is the $B$-orthogonal projection of $L_m$ onto the
tangent space of the graph. Changing only the last coordinate of
$L_m$ gives a vector in this space. The size of the change is
\[
  |(L_m)_r-\nu\tr(L_m)_z|
    =r\big|(1-\beta)J_i+\beta J_{i+1}\big|\lesssim rw
\]
by \eqref{e:active} and \eqref{e:slowm}. Equivalence of the metrics
and Lemma~\ref{l:scale} therefore give, for any bounded definable
germ $\varphi(z,r)$,
\begin{equation}\label{e:project}
  |\iota V-L_m|\lesssim rw,\qquad
  |D^*\varphi[V]|\le |L_m\varphi|+Crw\norm{D\varphi}=o(w).
\end{equation}
In particular $R_*(V)=o(w)$.

\medskip
\noindent\emph{Choice of the level.}
Normalize the gap by setting $Q=(\widehat F-c_i)/\Delta$.
We use \eqref{e:near} on the closed ball of radius two, now treating
$(z,r,\lambda)$ as parameters. We need a uniform bound over all triples
for which $\Delta>0$ and $Q$ is defined and $C^1$ in $y$ on a
neighborhood of this ball. In particular, we cannot discard a set of
exceptional $\lambda$'s. For each triple make the subdivision of the
minimizing section in its single real height variable. Only
differentiability and monotonicity in this variable were used in
\eqref{e:levelgrad} and the mean value estimate following it. The
endpoints of the subdivisions form a definable family with finite
fibers, so their number is uniformly bounded. More explicitly, take
the boundaries of the range and the exceptional points for one-variable
$C^2$ regularity, and add the boundaries of the sign sets of the first
and second derivatives of the components on the regular intervals.
This gives at most $N_0$ reference values $\theta_j$, with a bound
independent of $\lambda$, and
\[
                \min_j|Q-\theta_j|\le C|\nabla_y Q|.
\]
The constant depends only on the dimension and the radius of the
ball. We can pad the list by repetitions.

Let $\eps=1/(9(N_0+1))$ and
\[
    \mathcal B_i=\{1/3+3s\eps:s=0,\ldots,N_0\}\subset[1/3,2/3].
\]
Each $\theta_j$ is within distance less than $\eps$ of at most
one of these $N_0+1$ numbers. For fixed $\lambda$ the sets on which a given $\beta\in\mathcal B_i$
has distance at least $\eps$ from every $\theta_j$ thus cover a member
of $\bp$. Choose a $\beta$ for which this set belongs to $\bp$. As $H=0$ means $Q=\beta$,
we obtain there
\begin{equation}\label{e:balllower}
    |\nabla_y\widehat F|=\Delta|\nabla_y Q|\ge\eps\Delta/C,
      \qquad d=r^{-2}|\nabla_y\widehat F|\ge c w>0 .
\end{equation}

\medskip
\noindent\emph{Strict decrease.}
At a zero of $H$ write $\hat v=-\widehat g^{-1}\mathcal D\widehat F$,
$V_0=(V,0)$ and $Z=\hat v-V_0$. For $Y=(s,t)$ put
$|Y|_r=|s|+r|t|$. Subtracting the equation for $V$ from the gradient
equation gives
\begin{equation}\label{e:shift}
 \begin{aligned}
 \widehat g(Z,Y)&=-\mathcal D H[Y]-E[Y],\\
 E[Y]&=\widehat g(V_0,Y)-\ip{B_*V}{s}.
 \end{aligned}
\end{equation}
By the horizontal and mixed estimates in \eqref{e:metric} and
\eqref{e:project},
\[
    |E[Y]|\le CrR_*(V)|s|+Cr^2R_*(V)|t|=o(rw)|Y|_r.
\]
Apply \eqref{e:zero} to $H$ with base $(z,r)$ and direction $\iota V$,
and then \eqref{e:project} to the finitely many bounded functions
it supplies. By \eqref{e:balllower},
\[
     |\mathcal D H[V_0]|=|D^*H[V]|
       \le C|\nabla_y\widehat F|\,o(w)=o(r^2d^2).
\]
To compare the errors with $\widehat g(Z,Z)$, first test
\eqref{e:shift} on $Y=(0,\phi)$, where
$\phi=r^{-2}\nabla_y\widehat F$ and $|\phi|=d$. By the mixed and
vertical estimates,
\[
 r^2d^2=|\mathcal D H[0,\phi]|
       \le(1+o(1))|Z|_r\,rd+o(rw)\,rd .
\]
Since $d\ge cw>0$, division by $rd$ and absorption give
$rd\le4|Z|_r$. Taking $Y=Z$ in \eqref{e:shift} now gives
\begin{align*}
  \mathcal D H[\hat v]
   &=\mathcal D H[V_0]-\widehat g(Z,Z)-E[Z]\\
   &\le o(r^2d^2)-c|Z|_r^2+o(rw)|Z|_r\\
   &\le (-c+o(1))|Z|_r^2<0 .
\end{align*}
All the estimates at $H=0$ are uniform for $|y|\le2$ at the fixed
$\lambda$. This proves \eqref{e:inttest}. Only the finite set
$\mathcal B_i$, already chosen independently of $\lambda$, is needed
in advance.
\end{proof}

\section{Excursions of the normal radius}\label{sec:return}

We prove that $\rho$ is eventually positive and
$(b(t),\rho(t))\to\bp$. The two conclusions will follow from the
same observation about a large rise and fall of a logarithm.

\subsection{A consequence of the length estimate}
On a compact interval on which $\rho>0$, suppose that the spherical
parameters lie in a common neighborhood for \eqref{e:motion},
Lemma~\ref{l:cross} and Proposition~\ref{p:length}. Use the tests
$r,\chi_1,\ldots,\chi_k$ in that proposition. For fixed $\lambda,C$
write
\[
    v(t)=\log\frac{\rho(t)}{CH_\lambda(b(t))}
        =\log\rho(t)-\log C-\sum_{\mu=1}^k\lambda_\mu\log\chi_\mu(b(t)).
\]
For an interval in one group with representative $j$, we obtain
from \eqref{e:rate} and \eqref{e:length}
\begin{equation}\label{e:increment}
 \left|v(t)-v(s)-\int_s^t J_j(\lambda)(b(\tau),\rho(\tau))\,\dd\tau\right|
       \le K_r+\sum_\mu|\lambda_\mu|K_{\chi_\mu}=:K_\lambda .
\end{equation}
The bound holds up to the endpoints of each group interval by
approximating from within, since $v$ and the rates are continuous
on the compact interval. If $v=\log\rho$ we use only the test $r$,
with $J_j=L_j\log r$ and $K_\lambda$ replaced throughout by $K_r$.

Suppose the signs of all $J_j$ agree throughout the interval with
their respective signs along $\bp$. If $t_1<t_*<t_2$ and
\begin{equation}\label{e:rise}
        v(t_*)-v(t_1)>(N+1)K_\lambda,\qquad
        v(t_*)-v(t_2)>(N+1)K_\lambda,
\end{equation}
there is an earlier group $j$ with $J_j>0$ and a later group $j'$
with $J_{j'}<0$. Indeed, each of $[t_1,t_*]$, $[t_*,t_2]$ consists
of at most $N+1$ group intervals by Lemma~\ref{l:cross}. If all rates
in the first were nonpositive, addition of \eqref{e:increment} would
give $v(t_*)-v(t_1)\le (N+1)K_\lambda$. If all rates in the second
were nonnegative, it would give the analogous upper bound for
$v(t_*)-v(t_2)$. The two groups found this way are distinct since
their rates have opposite signs. Since the groups can only decrease,
\begin{equation}\label{e:signpair}
                        j>j',\qquad J_j>0>J_{j'} .
\end{equation}

\subsection{Nonempty lower class}

\begin{proposition}\label{p:lower}
If $\Lo\ne\varnothing$, then
\[
              \frac{\rho(t)}{l(b(t))}\longrightarrow+\infty
                              \qquad(l\in\Lo).
\]
In particular $\rho$ is eventually positive and $(b(t),\rho(t))\to\bp$.
\end{proposition}

\begin{proof}
Fix $l\in\Lo$. It suffices to prove $\rho>l(b)$ eventually, since we
can then apply this to every positive constant multiple of $l$.

\medskip
\noindent\emph{Simultaneous choices.}
Enlarge each finite set $\mathcal B_i$ of Proposition~\ref{p:inside}
by $1/2$. Apply Proposition~\ref{p:transfer} to the following finite
family of sets of triples $(b,r,\lambda)$.
\begin{enumerate}
\item For every tuple $\beta=(\beta_i)_i\in\prod_i\mathcal B_i$,
include $U_\beta\times\R^k$, where $U_\beta\in\bp$ is a common open
set for the spherical velocity estimates and the two results used
in \eqref{e:increment}. Intersect it with the domains of $C^1$
regularity of the $c_j$ and of positivity and $C^2$ regularity of
the $\chi_\mu$. These sets are independent of $\lambda$.
\item For every $j$, include the three sign sets of $J_j(\lambda)$.
\item Include $E_{i,\beta}$ for each split $i$ and every
$\beta\in\mathcal B_i$.
\end{enumerate}
Let $\lambda,C$ and $h=CH_\lambda$ be given by that proposition.
Thus $h\in\Lo$ and $h>l$ along $\bq$. Now, for each split satisfying
\eqref{e:active}, choose $\beta_i$ by Proposition~\ref{p:inside}.
For the other splits take $\beta_i=1/2$. Since all choices were
included in the finite family, \eqref{e:transfer} gives
\begin{equation}\label{e:inout}
 \begin{aligned}
 &(z,h(z),\lambda)\in E_{i,\beta_i}
    &&\text{along }\bq\text{ for every $i$ satisfying \eqref{e:active}},\\
 &(b(t),\rho(t))\in U_\beta,\quad
   \sgn J_j(\lambda)(b(t),\rho(t))=\sigma_j
    &&\text{if }\rho(t)\ge h(b(t)),\quad t\gg1 ,
 \end{aligned}
\end{equation}
where $\sigma_j$ is the sign of $J_j(\lambda)$ along $\bp$.

\medskip
\noindent\emph{Continuation through the balls.}
For each $i$ satisfying \eqref{e:active} define on a tail
\begin{equation}\label{e:glue}
  D_i(t)=
  \begin{cases}
   f(x(t))-m_i(b(t),\rho(t)),&\rho(t)\ge h(b(t)),\\
   f(x(t))-m_i(z(t),h(z(t))),&\rho(t)\le h(b(t)).
  \end{cases}
\end{equation}
For the second formula use Lemma~\ref{l:branch} with $M=2$ and
$M_0=3/2$, which applies by \eqref{e:smallh}. This gives $z\to\bq$
and $|y|<2$ on the inner region. The margin $1<3/2$ gives a local
$C^1$ extension of the inner coordinates at every point of the
interface $\rho=h(b)$. There $z=b$ by Lemma~\ref{l:branch}, so $D_i$
is continuous.

The first formula in \eqref{e:glue} has strictly negative derivative
at its zeros by \eqref{e:inout} and Lemma~\ref{l:cross}. For the second,
$Dh=h\ell_\lambda$ gives, for any differentiable $A$,
\[
 D\big(z\mapsto A(z,h(z))\big)[v]
       =D_z A[v]+\partial_r A\,h(z)\ell_\lambda\tr v
       =D^*A[v]\big|_{r=h(z)}.
\]
Thus \eqref{e:local}, in these coordinates, reads
$(\dot z,\dot y)=-\widehat g^{-1}\mathcal D\widehat F$.
By the first part of \eqref{e:inout}, at a zero of the second formula
its derivative is
\[
          \mathcal D H[-\widehat g^{-1}\mathcal D\widehat F]<0 .
\]
At a zero on the interface each of the two local extensions has
strictly negative derivative. They need not have the same derivative.
Each is positive just before the zero and negative just after it.
The same therefore holds for $D_i$, even if the two formulas alternate
infinitely often near that time.

As in Lemma~\ref{l:cross}, each $D_i$ has at most one zero on this
tail. There are only finitely many such $i$, so for some common $T$,
\begin{equation}\label{e:nozero}
       t\ge T\quad\Longrightarrow\quad D_i(t)\ne0
                    \quad\text{for all $i$ satisfying \eqref{e:active}} .
\end{equation}

\medskip
\noindent\emph{Exclusion of excursions.}
Suppose $\rho(t)\le h(b(t))$ at arbitrarily large times.
Since $h\in\Lo$, for any $A>(N+1)K_\lambda$ there are
$s_1<s_*<s_2$, all sufficiently late and larger than $T$, with
\[
 \frac{\rho(s_1)}{h(b(s_1))}\le1,\qquad
 \frac{\rho(s_*)}{h(b(s_*))}>e^A,\qquad
 \frac{\rho(s_2)}{h(b(s_2))}\le1 .
\]
The component $(t_1,t_2)$ of $\{\rho>h(b)\}$ containing $s_*$
has finite endpoints and $v(t_1)=v(t_2)=0$. On $[t_1,t_2]$ the
second part of \eqref{e:inout} holds, so \eqref{e:rise} with
$t_*=s_*$ gives \eqref{e:signpair}. Let $i$ be the split which
first separated these two groups. It satisfies \eqref{e:active}
by \eqref{e:opposite}. At times $\tau_1\le t_*\le\tau_2$ in the
two groups we have
\[
       D_i(\tau_1)=(F-m_i)(\tau_1)\ge0,\qquad
       D_i(\tau_2)=(F-m_i)(\tau_2)\le0 .
\]
Continuity contradicts \eqref{e:nozero}. Consequently
$\rho>h(b)>l(b)$ eventually, as required. The limit for each $l$
and the definition of $\Up$ now imply $(b,\rho)\to\bp$
by \eqref{e:cut}.
\end{proof}

\subsection{Empty lower class}

\begin{lemma}\label{l:zeros}
If $\Lo=\varnothing$, then $\rho(t)>0$ for all sufficiently large
$t$ and $(b(t),\rho(t))\to\bp$.
\end{lemma}

\begin{proof}
For each $E\in\bp$, \eqref{e:cut} now gives an open $D'\in\bq$
and a positive definable $\eta$ such that
\begin{equation}\label{e:smallr}
           b\in D',\quad 0<r<\eta(b)
                      \quad\Longrightarrow\quad (b,r)\in E .
\end{equation}
Since $\rho/\eta(b)\to0$, we have $(b(t),\rho(t))\in E$ for every
sufficiently large $t$ with $\rho(t)>0$. It remains to exclude late
zeros.

Take $\beta_i=1/2$ and use $v=\log\rho$. With $B=\diag(G,1)$,
\[
                  J_j=L_j\log r=-\frac{\partial_r c_j}{r}.
\]
Choose a common open $E\in\bp$ on which the spherical estimates hold,
the $c_j$ are ordered and $C^1$, and all $J_j$ have fixed signs.
Here the spherical estimates include \eqref{e:motion},
Lemma~\ref{l:cross} and Proposition~\ref{p:length} with test $r$.
On this set \eqref{e:signpair} is impossible. Indeed, fix
$b\in D'$ as in \eqref{e:smallr}. For $0<r<\eta(b)$ such a pair
would give
\[
        c_j-c_{j'}>0,\qquad
        \partial_r(c_j-c_{j'})=-r(J_j-J_{j'})<0 .
\]
Yet by \eqref{e:values},
\[
  0<c_j-c_{j'}\le c_N-c_0
     \le 2\sup_{|e|=1}|f(P(b)+r\Nf(b)e)-f(P(b))|
      \longrightarrow0\qquad(r\downarrow0),
\]
contrary to strict decrease. Only the two extreme values need be
attained on the sphere.

By Proposition~\ref{p:normal}, $\rho$ is positive at arbitrarily
large times. If it also vanished arbitrarily late, we could find an
arbitrarily late component $(t_1,t_2)$ of $\{\rho>0\}$ with two
finite endpoints. Fix $t_*\in(t_1,t_2)$. Then
\[
 \begin{aligned}
 \log\rho(t_*)-\log\rho(s)&\longrightarrow+\infty &&(s\downarrow t_1),\\
 \log\rho(t_*)-\log\rho(t)&\longrightarrow+\infty &&(t\uparrow t_2).
 \end{aligned}
\]
Apply \eqref{e:increment}--\eqref{e:rise} with the single test $r$
on a compact interval $[s,t]$ inside the component. They give
\eqref{e:signpair}, a contradiction.
\end{proof}

\begin{proof}[Proof of Theorem~\ref{t:def}]
Under the assumption of oscillation, Proposition~\ref{p:normal}
gave \eqref{e:normal}. Section~\ref{sec:radius} excluded
\eqref{e:comparable}. In the remaining case, Proposition~\ref{p:lower}
and Lemma~\ref{l:zeros} give
\[
       \rho(t)>0\quad(t\gg1),\qquad (b(t),\rho(t))\to\bp .
\]
Use Proposition~\ref{p:length} on this tail with $q=(b,\rho)$ and
$y=u/\rho$. For some $T$,
\[
        \int_T^\infty |\dot y(t)|\,\dd t<\infty,\qquad
        \lim_{t\to\infty}\frac{u(t)}{\rho(t)}=e\in S^{n-k-1}.
\]
For every definable $A\subset\R^{k+1}$ either $A\in\bp$ or $A^c\in\bp$,
so $(b(t),\rho(t))$ eventually stays on one side of each such test.
Together with convergence of $u/\rho$, this contradicts
Proposition~\ref{p:normal}(ii) and proves \eqref{e:eventual}.
\end{proof}

\section*{Formalization and source material}

The main results have been formalized in Lean~4 \cite{Lean} with
mathlib \cite{mathlib}, taking the two results of real geometry
in Section~\ref{sec:geo} as hypotheses. The sources and an earlier
manuscript are available at
\begin{center}
 \url{https://github.com/dingyn23/gradient-nonoscillation}
\end{center}
The formalization used for this paper was checked with Lean 4.36.0
and mathlib revision
\href{https://github.com/leanprover-community/mathlib4/tree/fc4f59e577feb1a4956671bc04ac18aaaf8cd842}{\texttt{fc4f59e5}}.
The repository records the use of GPT-6.3 Astra in Codex to generate
the mathematical proof, the formalization and the earlier manuscript.

The main argument is in \texttt{formal/MoussuProof.lean}.
The theorem \texttt{Answer.solution} has type
\texttt{Problem.Claim}, stated independently of the
proof in \texttt{formal/Problem.lean}. Its first hypothesis,
\texttt{Miller}, is the conjunction of o-minimality
and polynomial boundedness of $\Ran$. Its second hypothesis is the
implication from this conjunction to
\texttt{Preparation}, the assertion \eqref{e:prep}.
The proofs of the cited results of Miller and of van den Dries and
Speissegger lie outside the formalization.

The three conclusions of \texttt{Problem.Claim} concern
analytic zero set germs, intersections with tails
as in \eqref{e:finite}, and definable set germs
as in \eqref{e:eventual}. The last is stated for a convergent
negative gradient trajectory. In \texttt{formal/Statement.lean},
\texttt{analytic\_sign} gives the sign assertion in
coordinates and \texttt{all\_or\_finite} gives the
assertion for closed analytic sets on the entire trajectory. The
finite-component assertion of Corollary~\ref{c:finiteness} for locally
definable sets is deduced in this paper.

\end{document}